\RequirePackage{fix-cm}
\documentclass[smallextended]{svjour3}
\smartqed
\journalname{Journal of Scientific Computing}

\usepackage{graphicx}
\usepackage{cite}
\usepackage{subcaption}
\usepackage[export]{adjustbox}
\usepackage{amsmath,amssymb,mathtools}
\usepackage{stmaryrd}
\SetSymbolFont{stmry}{bold}{U}{stmry}{m}{n}
\usepackage{booktabs,multirow}
\usepackage{xspace}
\usepackage{acro}
\usepackage{xcolor}
\usepackage{microtype}
\usepackage{needspace}
\usepackage{hyperref}
\hypersetup{
    colorlinks,linkcolor=black,citecolor=black,urlcolor=blue!80!black,
    pdftitle={Perturbation growth in the Euler density-wave problem},
    pdfauthor={Alex Bercik and David W. Zingg}
}
\newcommand{\figref}[1]{Figure~\ref{#1}}

\newcommand{\etal}{\emph{et~al.}\xspace}
\newcommand{\eg}{e.g.\@\xspace}
\newcommand{\ie}{i.e.\@\xspace}

\newcommand{\norm}[1]{\left\lVert #1 \right\rVert}
\newcommand{\abs}[1]{\left\lvert #1 \right\rvert}
\newcommand{\mean}[1]{\left\{\!\!\left\{ #1 \right\}\!\!\right\}}
\newcommand{\jump}[1]{\left\llbracket #1 \right\rrbracket}

\newcommand{\order}[1]{\ensuremath{\mathop{}\!\mathcal{O}\!\left(h^{#1}\right)}}
\newcommand{\defn}{\coloneqq}

\newcommand{\T}{\mathrm{T}}

\newcommand{\bsym}[1]{\ensuremath{\boldsymbol{#1}}}
\renewcommand{\vec}[1]{\ensuremath{\bsym{#1}}}
\newcommand{\fnc}[1]{\ensuremath{\mathcal{#1}}}
\newcommand{\vecfnc}[1]{\ensuremath{\bsym{\mathcal{#1}}}}
\newcommand{\mat}[1]{\ensuremath{\mathsf{#1}}}

\newcommand{\bu}{\ensuremath{\vec{u}}}

\newcommand{\bw}{\ensuremath{\vec{w}}}
\newcommand{\bx}{\ensuremath{\vec{\mathrm{x}}}}
\newcommand{\bU}{\ensuremath{\vecfnc{U}}}
\newcommand{\x}{\ensuremath{\mathrm{x}}}

\newcommand{\Idty}{\ensuremath{\mat{I}}}
\newcommand{\Hnrm}{\ensuremath{\mat{H}}}

\newcommand{\pder}[2][]{\dfrac{\partial #1}{\partial #2}}
\newcommand{\der}[2][]{\dfrac{\mathrm{d} #1}{\mathrm{d} #2}}

\begin{document}

\title{Unphysical perturbation growth in flux-differencing semidiscretizations of the Euler density-wave problem: the role of acoustic energy conservation}
\titlerunning{Unphysical perturbation growth in the Euler density-wave problem}

\author{Alex Bercik \and David W. Zingg}
\institute{A.\ Bercik \at
    University of Toronto Institute for Aerospace Studies, Toronto, Canada \\
    \email{alex.bercik@mail.utoronto.ca}
    \and D.\ W.\ Zingg \at
    University of Toronto Institute for Aerospace Studies, Toronto, Canada \\
    \email{david.zingg@utoronto.ca}}
\date{}
\maketitle

\begin{abstract}
We study unphysical perturbation growth in flux-differencing discretizations of the density-wave problem for the Euler equations. We identify a property of two-point fluxes, \emph{acoustic energy conservation}, that guarantees the absence of sustained perturbation growth. We show that several popular entropy-conservative and kinetic-energy preserving fluxes fail to preserve acoustic energy, and demonstrate how this leads to unphysical perturbation growth that can compromise the accuracy and robustness of numerical simulations. 
We further show how entropy-conservative fluxes can be modified to preserve acoustic energy, but prove that these modifications come at the cost of introducing pressure dependence in the mass flux.
The performance of entropy-conservative discretizations of the density-wave problem in near-vacuum conditions is studied in the context of acoustic energy conservation, and the impact of perturbation growth is compared to the inaccuracy of the logarithmic mean as a driver of the robustness issues near vacuum.


\end{abstract}
\vspace{8pt}

\section{Introduction}
\label{sec:introduction}

Flux-differencing provides a general framework for constructing high-order spatial semidiscretizations of conservation laws. Originally developed in~\cite{lefloch2002} and extended to finite domains in~\cite{fisher2013high}, it approximates the derivative of a flux through a combination of flux differences, where a supplied derivative operator determines the high-order reconstruction and a two-point flux function determines the numerical properties of the scheme~\cite{gassner2016split,ranocha2018comparison}. For example, a central flux recovers standard conservative-form schemes, the flux of Kennedy and Gruber defines their kinetic-energy preserving split-form scheme~\cite{kennedyGruber2008,gassner2016split}, and a two-point flux satisfying the shuffle condition of Tadmor~\cite{tadmor1987numerical,tadmor2003entropy} leads to an entropy-conservative scheme~\cite{fisher2013high}. 
It is particularly in this latter application that flux-differencing has seen widespread adoption, forming the foundation of many high-order entropy-stable schemes that enable the robust simulation of challenging problems in fluid dynamics~\cite{carpenter2014,chan2018,chen2017,crean2018entropy}.

A key ingredient in constructing flux-differencing schemes on finite domains is the use of summation-by-parts (SBP) operators and simultaneous approximation terms (SATs) for enforcing boundary conditions~\cite{fisher2013high}.
SBP operators reproduce integration by parts at the discrete level, allowing conservation and stability arguments for the continuous equations to carry over to the semidiscretization.
By selecting the SBP operator appropriately, one can construct flux-differencing schemes that can equivalently be viewed as finite-difference~\cite{fisher2013high,crean2018entropy}, finite-volume~\cite{chandrashekar2013,fisher2013high}, continuous Galerkin~\cite{Hicken2020}, discontinuous Galerkin~\cite{carpenter2014,chan2018,gassner2016split}, and even point-cloud methods~\cite{hicken2025pointcloud}.
For more details on the SBP-SAT framework and entropy-stable methods, we refer to the reviews in~\cite{delReyFernandez2014review,chen2020review,gassnerWinters2021review}.

Despite the practical success of non-central flux-differencing and entropy-stable methods, recent work suggested that they are sensitive to local linear instabilities, meaning that perturbations can grow faster in the numerical simulation than in the corresponding continuous linearized problem~\cite{gassner_stability_2022}. Ultimately, this unphysical perturbation growth compromises the accuracy of the simulation and can trigger positivity violations of thermodynamic variables. In~\cite{gassner_stability_2022,ranocha2022preventing}, these local linear instabilities were diagnosed by linearizing the nonlinear semidiscretization about a given
baseflow state and examining the spectrum of the resulting Jacobian. In model problems for which the continuous linearized problem has a purely imaginary spectrum, eigenvalues of the semidiscrete Jacobian with
positive real parts were taken to indicate unphysical modal perturbation growth. 

This view was later challenged in~\cite{bercik_local_stability}, which demonstrated that frozen-time eigenvalues provide misleading information regarding perturbation growth and proposed to instead use Floquet analysis to study the stability of the time-periodic linearized operators. With this new approach, the authors showed that nonlinear entropy-stable flux-differencing semidiscretizations of the linear advection equation exhibit no sustained perturbation growth. Furthermore, when genuine perturbation growth did occur for alternative split-form schemes, it was shown to be easily controlled through small amounts of interface and volume dissipation. While the majority of the analysis was restricted to the variable-coefficient advection equation, a near-vacuum Euler density-wave problem for which many entropy-stable flux-differencing schemes exhibit robustness issues was also briefly studied. Where these failures were previously attributed to local linear instabilities~\cite{gassner_stability_2022,ranocha2022preventing}, the work of~\cite{bercik_local_stability} instead suggested that they are better understood as a problem of accuracy and conditioning resulting from the inaccuracy of logarithmic means at near vacuum states.

Here we examine this density-wave problem for the Euler equations in more detail. In \S\ref{sec:linearized-density-wave} we first study the continuous problem and establish the expected perturbation behaviour, including the characterization of a conserved quantity for the linearized problem, first identified in~\cite{singh2021}, which we define as~\emph{acoustic energy}. In \S\ref{sec:flux-differencing-scheme} we then introduce flux-differencing discretizations and review entropy conservation, kinetic energy preservation, and pressure equilibrium preservation as properties of two-point fluxes in \S\ref{sec:entropy-conservation}, \S\ref{sec:kinetic-energy-preservation}, and \S\ref{sec:pressure-equilibrium-preservation}, respectively. In \S\ref{sec:euler-two-point-fluxes} we list several popular two-point fluxes for the Euler equations and highlight their respective properties.
In \S\ref{sec:away-from-vacuum} we turn to the study of flux-differencing semidiscretizations for the Euler density-wave problem away from vacuum. Using Floquet analysis and numerical simulations, in \S\ref{sec:floquet-euler_initial} we show that many two-point fluxes exhibit unphysical perturbation growth. In \S\ref{sec:discrete-acoustic-energy-conservation} we therefore establish general conditions on two-point fluxes that guarantee the absence of sustained unphysical perturbation growth by preserving acoustic energy at the semidiscrete level. In \S\ref{sec:twopoint-flux-survey} we revisit the various two-point fluxes introduced earlier and characterize their ability to conserve acoustic energy. As popular entropy-conservative fluxes are shown to allow unphysical perturbation growth for this density-wave problem, we introduce corrections in \S\ref{dw-sec:ec_kep_pep_rec} that restore discrete acoustic energy conservation and verify the results using Floquet analysis in \S\ref{sec:revisited-experiments}. We show in \S\ref{dw-sec:relaxed_kep_tradeoff}, however, that these corrections come at the cost of introducing pressure dependence in the mass flux. Finally, in \S\ref{sec:vacuum-euler} we study the problematic near-vacuum regime and show that if the acoustic energy defect is sufficiently large, unphysical perturbation growth can indeed be the main driver of the observed robustness issues. In \S\ref{sec:conclusions} we conclude with a summary of the results and outline future work.

\Needspace{6\baselineskip}
\section{The density-wave problem}
\label{sec:linearized-density-wave}

\subsection{The continuous problem}

The one-dimensional compressible Euler equations are
\begin{equation} \label{eq:euler-state-flux}
    \pder[\bU]{t}+\pder[\vecfnc{F}(\bU)]{x}=\vec{0},
    \qquad
    \bU \defn \begin{bmatrix}\rho\\\rho v\\e\end{bmatrix},
    \qquad
    \vecfnc{F}(\bU) \defn \begin{bmatrix}\rho v\\\rho v^2+p\\v(e+p)\end{bmatrix},
\end{equation}
where $\rho$ is density, $v$ is velocity, $e$ is total energy per unit volume, and $p$ is pressure, which for a calorically perfect gas is given by
\begin{equation*} 
    p=(\gamma-1)\left(e-\tfrac12\rho v^2\right).
\end{equation*}
with $\gamma=1.4$.
Under periodic boundary conditions, the \emph{density-wave problem} from \cite{gassner_stability_2022, shima2021preventing} is characterized by setting a constant pressure and velocity in~\eqref{eq:euler-state-flux}, \ie
\begin{equation} \label{eq:density-wave-problem}
\begin{gathered}
    \rho(x,t) = r(x - v_0t), \qquad v(x,t) = v_0, \qquad p(x,t) = p_0, \\ 
    (x,t) \in [-L,L] \times [0,\infty),
\end{gathered}
\end{equation}
for some positive, continuously differentiable, $2L$-periodic density profile $r$, constant velocity $v_0 \in \mathbb{R}$ and constant pressure $p_0 \in \mathbb{R}_{>0}$. Direct substitution in~\eqref{eq:euler-state-flux} yields the simple system
\begin{equation*}
    \pder[\vecfnc{U}]{t}
    +\pder[\vecfnc{F}(\vecfnc{U})]{x}
    =
    \begin{bmatrix}
        1\\ v_0\\ v_0^2/2
    \end{bmatrix}
    \left(
        \pder[\rho]{t}+v_0\pder[\rho]{x}
    \right)
    =\vec{0}.
\end{equation*}
All three conservation laws collapse to a single constant-coefficient advection equation. We correspondingly define the \emph{density-wave manifold} as the invariant set
\begin{equation} \label{eq:density-wave-manifold}
    \mathcal{M}_{v_0,p_0}
    \defn
    \left\lbrace
        \bU(\rho)
        =\begin{bmatrix}
            \rho \,\, & \rho v_0 \,\, & p_0/(\gamma-1)+\rho v_0^2/2
        \end{bmatrix}^{\T}
        : \rho>0
    \right\rbrace.
\end{equation}

\subsection{Perturbation dynamics}

Suppose we linearize the one-dimensional Euler equations~\eqref{eq:euler-state-flux} about the density-wave solution~\eqref{eq:density-wave-problem}. That is, we decompose the primitive state $\vec{q}\defn\left[\rho \,\,\, v \,\,\, p\right]^\T$ into a periodic baseflow $\vec{q}_0\defn\left[r(x-v_0t) \,\,\, v_0 \,\,\, p_0\right]^\T$ plus a small perturbation $\vec{q}_1\defn\left[\rho_1 \,\,\, v_1 \,\,\, p_1\right]^\T$. Linearizing the primitive equations (\eg see \cite{kreiss1989initial}) yields
\begin{gather} \label{eq:density-wave-linearized-laboratory}
\begin{gathered}
        \pder[\rho_1]{t}+v_0\pder[\rho_1]{x}
            +\pder{x}\left(r v_1\right)=0, \qquad
        \pder[v_1]{t}+v_0\pder[v_1]{x}
            +\frac{1}{r}\pder[p_1]{x}=0,\\
        \pder[p_1]{t}+v_0\pder[p_1]{x}
            +\gamma p_0\pder[v_1]{x}=0.
\end{gathered}
\end{gather}
We use primitive variables because it makes the following analysis easier, though all linearizations (\eg in conservative variables) are formally equivalent.
Since the baseflow is convected periodically, we introduce the co-moving coordinate $y \defn x-v_0t$ such that the baseflow $r=r(y)$ is steady in this co-moving frame. Correspondingly, \eqref{eq:density-wave-linearized-laboratory} can be rewritten as a spatially varying but time-invariant linear system (\ie depending on $y$ but not $t$),
\begin{equation} \label{eq:density-wave-linearized-co-moving}
        \pder[\rho_1]{t}+\pder{y}\left(r v_1\right)=0,\qquad
        \pder[v_1]{t}+\frac{1}{r}\pder[p_1]{y}=0,\qquad
        \pder[p_1]{t}+\gamma p_0\pder[v_1]{y}=0.
\end{equation}
The last two equations for $v_1$ and $p_1$ are independent of $\rho_1$ and hence form an \emph{acoustic subsystem}. The density perturbation is driven by the acoustic variables through the first equation, but only in a one-way coupling. Therefore, we can analyze the stability of this subsystem independently of the density perturbation.

A weighted energy estimate can be established for the acoustic subsystem.
Assuming sufficient smoothness in the baseflow and perturbations, we multiply the velocity and pressure equations in \eqref{eq:density-wave-linearized-co-moving} by $r v_1$ and $p_1/(\gamma p_0)$, respectively, then add them and use the chain rule to obtain the auxiliary conservation law
\begin{equation*} 
    \pder{t}\left(\frac{r v_1^2}{2}
        +\frac{p_1^2}{2\gamma p_0}\right)
    +\pder{y}\left(v_1p_1\right)=0.
\end{equation*}
Let $\vec{q}_{\mathrm{ac}}\defn\left[v_1 \,\,\, p_1\right]^\T$ denote the linearized acoustic variables. We then define the \emph{acoustic energy} through the weighted seminorm
\begin{equation} \label{eq:density-wave-acoustic-norm-conservation}
    \norm{\vec{q}_1(t)}_{\mathrm{ac}}^2
    \defn   
    \int_{-L}^{L}\left[
        r(x-v_0t)v_1(x,t)^2+\frac{p_1(x,t)^2}{\gamma p_0}
    \right] \mathrm{d}x,
\end{equation}
which is conserved under periodic boundary conditions, \ie $\norm{\vec{q}_1(t)}_{\mathrm{ac}} = \norm{\vec{q}_1(0)}_{\mathrm{ac}}$ $\forall t \geq0$. 

\begin{remark}
    This conserved acoustic energy \eqref{eq:density-wave-acoustic-norm-conservation}, which was called a ``reduced energy'' in~\cite{singh2021}, is specific to the density-wave problem. Future work can explore the generalization of this work to broader problems, possibly through the disturbance-energy transport identities of~\cite{myers1986,myers1991}.
\end{remark}

Restricted to the acoustic subsystem $\vec{q}_{\mathrm{ac}}$, the acoustic energy is a proper weighted norm and a system analogue of the ``$a$-norm'' energy defined in~\cite{manzanero} for the variable-coefficient linear advection equation. Using the same norm equivalence arguments therein establishes the following uniform bound on $\vec{q}_{\mathrm{ac}}$:
\begin{equation} \label{eq:density-wave-acoustic-bound}
    \norm{\vec{q}_{\mathrm{ac}}(t)}^2
    \leq
    \frac{\max\left\{\max_{y \in [-L,L]} r(y),\, 1/(\gamma p_0)\right\}}
        {\min\left\{\min_{y \in [-L,L]} r(y),\, 1/(\gamma p_0)\right\}}
    \norm{\vec{q}_{\mathrm{ac}}(0)}^2,
    \qquad t\geq0.
\end{equation}
A similar bound can be established from below. We first restrict our attention to the acoustic subsystem. On $L^2_{\mathrm{per}}([-L,L])^2$, we define the acoustic generator $\fnc{A}_{\mathrm{ac}}$ of~\eqref{eq:density-wave-linearized-co-moving} in the co-moving frame with domain $\fnc{D}(\fnc{A}_{\mathrm{ac}}) = H^1_{\mathrm{per}}([-L,L])^2$ as
\begin{equation} \label{eq:density-wave-acoustic-generator}
    \pder[\vec{q}_{\mathrm{ac}}]{t}=\fnc{A}_{\mathrm{ac}}\vec{q}_{\mathrm{ac}},
    \qquad
    \fnc{A}_{\mathrm{ac}}\vec{q}_{\mathrm{ac}}
    \defn-
    \begin{bmatrix} \displaystyle
        \frac{1}{r}\pder[p_1]{y}\\
        \gamma p_0\pder[v_1]{y}
    \end{bmatrix}.
\end{equation}
Since $r$ is positive, differentiable, and periodic, the subsystem~\eqref{eq:density-wave-acoustic-generator} is a well-posed coupled linear advection problem. The uniform boundedness of~\eqref{eq:density-wave-acoustic-bound} then implies that $\fnc{A}_{\mathrm{ac}}$ has a purely imaginary spectrum,
$\sigma_{L^2([-L,L])^2}\left(\fnc{A}_{\mathrm{ac}}\right)\subset i \mathbb{R}$~\cite{EngelNagel}. 
To extend this result to the full perturbation $\vec{q}_1$, we rewrite the co-moving system \eqref{eq:density-wave-linearized-co-moving} in operator form as
\begin{equation} \label{eq:density-wave-full-generator}
    \pder[\vec{q}_1]{t}=\fnc{A}_{\mathrm{dw}}\vec{q}_1,
    \qquad
    \fnc{A}_{\mathrm{dw}}
    \defn
    \begin{bmatrix}
        0&\fnc{B}_{\mathrm{dw}}\\
        0&\fnc{A}_{\mathrm{ac}}
    \end{bmatrix},
    \qquad
    \fnc{B}_{\mathrm{dw}}\vec{q}_{\mathrm{ac}}
    \defn-\pder{y}\left(r v_1\right),
\end{equation}
where $\fnc{D}(\fnc{A}_{\mathrm{dw}}) = L^2_{\mathrm{per}}([-L,L])\times H^1_{\mathrm{per}}([-L,L])^2$. Consider some $\lambda \in \mathbb{C}$, but temporarily assume $\lambda \notin i \mathbb{R}$ so that it is in the resolvent set of $\fnc{A}_{\mathrm{ac}}$. Examining the resolvent of $\fnc{A}_{\mathrm{dw}}$,
\begin{equation*}
    (\lambda\Idty-\fnc{A}_{\mathrm{dw}})^{-1}
    = \begin{bmatrix}
        \lambda & -\fnc{B}_{\mathrm{dw}} \\
        0 & \lambda \Idty - \fnc{A}_{\mathrm{ac}}
    \end{bmatrix}^{-1}
    =\begin{bmatrix}
        \lambda^{-1}
        &\lambda^{-1}\fnc{B}_{\mathrm{dw}}
            (\lambda\Idty-\fnc{A}_{\mathrm{ac}})^{-1}\\
        0&(\lambda\Idty-\fnc{A}_{\mathrm{ac}})^{-1}
    \end{bmatrix},
\end{equation*}
we see that $(\lambda\Idty-\fnc{A}_{\mathrm{dw}})$ fails to be invertible only if either $\lambda = 0$ or $(\lambda\Idty-\fnc{A}_{\mathrm{ac}})$ is not invertible. Furthermore, if $\lambda\neq0$ is an eigenvalue of $\fnc{A}_{\mathrm{ac}}$ with eigenvector $\vec{z}$, it is easy to verify that $\lambda$ is also an eigenvalue of $\fnc{A}_{\mathrm{dw}}$ with eigenvector $\left[ \tfrac{1}{\lambda} \fnc{B}_{\mathrm{dw}} \vec{z} \,\,\, \vec{z} \right]^\T$. 
We conclude that the spectrum of $\fnc{A}_{\mathrm{dw}}$ is also purely imaginary:
\begin{equation} \label{eq:spectrum-density-wave}
\sigma_{L^2([-L,L])^3}\left(\fnc{A}_{\mathrm{dw}}\right) = \{ 0 \} \cup \sigma_{L^2([-L,L])^2}\left(\fnc{A}_{\mathrm{ac}}\right)\subset i \mathbb{R}.
\end{equation}

For finite-dimensional operators resulting from a numerical semidiscretization, such a spectral bound suffices to rule out exponential perturbation growth.
However, for infinite-dimensional operators, this spectral bound does not directly imply a uniform bound on actual perturbation growth. Consider, for example, the following phase-shift perturbation with $\kappa \neq 0$ and nonconstant $r$:
\begin{equation*} 
\begin{gathered}
    \vec{z}_1 \defn \begin{bmatrix}
        0 \\ \kappa \\ 0
    \end{bmatrix} ,
    \qquad
    \vec{z}_0 \defn \begin{bmatrix}
        -\kappa \pder[r]{y} \\ 0 \\ 0
    \end{bmatrix} \quad
    \implies \quad
    \begin{aligned}
        \fnc{A}_{\mathrm{dw}}\vec{z}_1 &= \vec{z}_0, \\
        \fnc{A}_{\mathrm{dw}}\vec{z}_0 &= \vec{0}.
    \end{aligned}
\end{gathered}
\end{equation*}
Therefore, the eigenvalue $\lambda = 0$ has a length-two Jordan chain, and the initial data $\vec{z}_1$ has the solution $\vec{q}_1(t)=\vec{z}_1+t\vec{z}_0$. Its density component grows linearly, corresponding to a phase drift between two baseflows. 
More generally, eliminating $\partial v_1 / \partial y$ between the first and third equations
of~\eqref{eq:density-wave-linearized-co-moving} gives
\[
    \partial_t\!\left(\rho_1-\frac{r}{\gamma p_0}p_1\right)=-r'v_1.
\]
Integrating in time at fixed $y$ then gives
\[
    \rho_1(t)-\rho_1(0)
    =\frac{r}{\gamma p_0}\bigl(p_1(t)-p_1(0)\bigr)
    -r'\int_0^t v_1(s)\,\mathrm{d}s,
\]
where $p_1$ and $v_1$ are bounded uniformly by~\eqref{eq:density-wave-acoustic-bound}, while $r$ and $r'$ are bounded by assumption. Therefore, the pressure term on the right-hand side is uniformly bounded, while the time-integrated velocity term is bounded by a constant times $t$. Overall, we conclude that density perturbations can grow at most linearly in $L^2$. Exponential perturbation growth is impossible.

We conclude by drawing attention to the subtle point that although the original linearized system~\eqref{eq:density-wave-linearized-laboratory} is time-varying, 
we are able to transform it into a co-moving frame in which the dynamics are time-invariant such that the spectral bounds become informative.
Furthermore, since the two frames are related by a time-periodic translation operator with period $T=2L/|v_0|$, the one-period evolution operators of the two frames coincide, $\Phi(T)= e^{T\fnc{A}_{\mathrm{dw}}}$.
This reduction of a time-periodic system to a time-invariant one through a periodic change of coordinates is a direct application of Floquet analysis.

\section{Flux-differencing discretizations}
\label{sec:flux-differencing-scheme}

Consider a nodal distribution $\bx \in \mathbb{R}^{N_\mathrm{n}}$ with $\x_i \in [-L,L]$ on which we define a positive diagonal quadrature matrix $\Hnrm$ and a periodic (\ie with no SATs) SBP derivative operator $\mat{D} = \Hnrm^{-1} \mat{Q}$ approximating $\partial / \partial x$ that satisfies $\mat{D}\vec{1} = \vec{0}$ and $\mat{Q} = -\mat{Q}^\T$.
At node $i$, a non-dissipative flux-differencing semidiscretization (\eg \cite{fisher2013high,gassner2016split}) of \eqref{eq:euler-state-flux} is given by
\begin{equation}
    \label{eq:flux-differencing-strong-form}
    \der[\vec u_i]{t}
    =-2\sum_{j=1}^{N_{\mathrm n}}\mat D_{ij}\vecfnc F^\star(\vec u_i,\vec u_j),
\end{equation}
where $\vecfnc F^\star$ is a symmetric and consistent two-point flux, \ie $\vecfnc F^\star(\vec u_i,\vec u_j)=\vecfnc F^\star(\vec u_j,\vec u_i)$ and $\vecfnc F^\star(\vec u_i,\vec u_i)=\vecfnc F(\vec u_i)$ . 
In Appendix~\ref{app:periodic-sbp-assembly}, we show how to rewrite non-dissipative multi-block SBP-SAT flux-differencing semidiscretizations in the form~\eqref{eq:flux-differencing-strong-form} through a global assembly. Therefore, although we explicitly consider only periodic SBP operators in the following analysis, all of the results extend immediately to the more general multi-block and multi-element case.

\subsection{Entropy conservation}
\label{sec:entropy-conservation}

The compressible Euler equations admit an entire family of valid entropy pairs ($\fnc{S}, \fnc{G}$) that symmetrize the system~\eqref{eq:euler-state-flux} and for smooth solutions lead to an auxiliary conservation law in the entropy $\fnc{S}$~\cite{harten1983symmetric}. The only member of this family (up to affine transformations in $s$) that extends to the compressible Navier--Stokes equations is given by~\cite{hughes1986symmetric}
\begin{equation} \label{eq:euler-mathematical-entropy}
    \fnc S=-\frac{\rho s}{\gamma-1},\qquad
    \fnc{G}=v \fnc S,\qquad
    \vecfnc W=\begin{bmatrix}
        \dfrac{\gamma-s}{\gamma-1}-\dfrac{\rho v^2}{2p} \,\, &
        \dfrac{\rho v}{p} \,\, &
        -\dfrac{\rho}{p}
    \end{bmatrix}^\T,
\end{equation}
where $s\defn\log(p/\rho^\gamma)$ is the specific entropy per unit mass,
\mbox{$\vecfnc W \defn \partial\fnc S/\partial\bU$} are the entropy variables, and the entropy flux potential is
\mbox{$\Psi \defn \vecfnc W^\T\vecfnc F-\fnc G = \rho v$}. 
For a two-point numerical flux $\vecfnc F^\star$, the Tadmor shuffle
condition~\cite{tadmor1987numerical,tadmor2003entropy} is
\begin{equation} \label{eq:tadmor-shuffle}
    \left(\vec w_j-\vec w_i\right)^\T\vecfnc F^\star(\vec u_i,\vec u_j)
    =\psi_j-\psi_i,\qquad
    \vec w_i \defn \vecfnc W(\vec u_i),\quad \psi_i \defn \Psi(\vec u_i),
\end{equation}
and leads to the following definition.

\begin{definition}[Eq. 4.5b of \cite{tadmor1987numerical}]
    A symmetric, consistent two-point flux $\vecfnc F^\star$ is \emph{entropy-conservative} (EC) if it satisfies the Tadmor shuffle condition \eqref{eq:tadmor-shuffle}.
\end{definition}

With periodic boundaries and an EC two-point flux, \eqref{eq:flux-differencing-strong-form} conserves the global entropy $\sum_i\Hnrm_{ii}\fnc S(\vec u_i)$ at the semidiscrete level.
The proof is standard and can be found in~\cite{fisher2013high,carpenter2014,crean2018entropy}.

\subsection{Kinetic energy preservation}
\label{sec:kinetic-energy-preservation}

Let the subscripts $\rho$, $\rho v$, and $e$ denote the density, momentum, and total energy components of a flux vector $\vecfnc{F}$, respectively. We can split the Euler flux~\eqref{eq:euler-state-flux} into a convective part and a pressure-work part, $\vecfnc{F} = \vecfnc{F}^{\mathrm{(conv)}} + \vecfnc{F}^{(p)}$, where
\[
\vecfnc{F} =
\begin{bmatrix}
    \fnc{F}_\rho \\ \fnc{F}_{\rho v} \\ \fnc{F}_{e}
\end{bmatrix} , \qquad
\vecfnc{F}^{\mathrm{(conv)}} \defn \begin{bmatrix}
    \rho v \\ \rho v^2 \\ v e
\end{bmatrix} , \qquad
\vecfnc{F}^{(p)} \defn \begin{bmatrix}
    0 \\ p \\ v p
\end{bmatrix} .
\]
Although the kinetic energy $\fnc{S}_{\mathrm{KE}}\defn \tfrac12\rho v^2$ is not a valid mathematical entropy for the full flux in~\eqref{eq:euler-state-flux} as it has a singular Hessian\footnote{We require the entropy to be strictly convex in the conservative variables so that entropy estimates can be used to control the full state~\cite[Appendix~G]{bercik_local_stability}. Mere convexity is insufficient. For example, density is a convex entropy of the Euler equations, but gives no control over momentum or total energy. Likewise, kinetic energy is independent of $e$ at fixed density and momentum, so it fails strict convexity and has a singular Hessian at every admissible state.}, it is a convex function of the conservative variables $\bU$ and satisfies the following auxiliary balance law,
\begin{equation} \label{eq:kinetic-energy-balance}
    \pder[\fnc{S}_{\mathrm{KE}}]{t}
    +\pder{x} \left( v \left(\fnc{S}_{\mathrm{KE}} + p \right) \right)
    = p \pder[v]{x}.
\end{equation}
For the convective flux $\vecfnc{F}^{\mathrm{(conv)}}$ taken on its own, however, the kinetic energy does define a valid entropy pair ($\fnc{S}_{\mathrm{KE}},\fnc{G}_{\mathrm{KE}}$) with $\fnc{G}_{\mathrm{KE}}=v\fnc{S}_{\mathrm{KE}}$. 
The corresponding entropy variables are $\vecfnc{W}_{\mathrm{KE}}=\left[-\tfrac12v^2\,\,\,v\,\,\,0\right]^\T$ and
the entropy flux potential is $\Psi_{\mathrm{KE}}=0$. Applying the shuffle condition~\eqref{eq:tadmor-shuffle} to the convective flux gives the following discrete condition~\cite{shadpey2019highorder},
\begin{equation} \label{eq:KEP_full}
    \jump{\vecfnc{W}_{\mathrm{KE}}^{\T}}^{ij}
    \vecfnc{F}^{\star\mathrm{(conv)}}(\bu_i,\bu_j)
    =\jump{v}^{ij} \left( \fnc{F}_{\rho v}^{\star\mathrm{(conv)}}(\bu_i,\bu_j) - \mean{v}^{ij}\fnc{F}_{\rho}^{\star}(\bu_i,\bu_j) \right)=0,
\end{equation}
where we have introduced the following notation for the arithmetic mean and jump of two nodal values,
\begin{equation} \label{eq:arithmetic_mean}
    \mean{a}^{ij} \defn \tfrac12 \left( a_i+a_j \right),\qquad
    \jump{a}^{ij} \defn a_j-a_i.
\end{equation}
For convenience we will often drop the subscripts $ij$ when the context is clear.
Requiring~\eqref{eq:KEP_full} to hold for arbitrary jumps $\jump{v}$ leads to the condition
\begin{equation} \label{eq:KEP_jameson}
     \fnc{F}_{\rho v}^{\star\mathrm{(conv)}} = \mean{v} \fnc{F}_{\rho}^{\star} .
\end{equation}
This is precisely Jameson's \emph{kinetic energy preservation} (KEP) condition~\cite{jameson2008kinetic}. In~\cite{ranocha2018comparison}, however, Ranocha noted that any consistent two-point flux can be made to satisfy this condition by formally defining $\fnc{F}_{\rho v}^{\star(p)} \defn \fnc{F}_{\rho v}^{\star}-\mean{v} \fnc{F}_{\rho}^{\star}$. In a follow-up work, he therefore argued to remove this ambiguity by requiring an arithmetic-mean pressure flux~\cite{ranocha2020entropy}, which is supported by numerical experiments showing better kinetic energy preservation properties~\cite{gassner2016split}. Here, we follow this restricted notion of KEP through the following definition.

\begin{definition}[Definition 1 of \cite{ranocha2020entropy}]
    \label{defn:euler-kep-flux}
    A symmetric, consistent two-point flux is \emph{kinetic-energy
    preserving} (KEP) for the Euler equations if
    \begin{equation}
        \fnc{F}_{\rho v}^{\star}
        =\mean{v}\fnc{F}_{\rho}^{\star}+\mean{p}.
        \label{eq:euler-kep-condition}
    \end{equation}
\end{definition}

\subsection{Pressure equilibrium preservation}
\label{sec:pressure-equilibrium-preservation}

Pressure equilibrium preservation (PEP) refers to the ability of a semidiscretization to maintain initially uniform pressure and velocity fields in the presence of density variations, 
which has been numerically demonstrated to improve simulations of the density-wave problem~\cite{shima2021preventing}.
It asserts that the density-wave manifold $\fnc{M}_{v_0,p_0}$ is invariant under semidiscretization. That is, if $\bu(0) \in \fnc{M}_{v_0,p_0}$, then $\bu(t) \in \fnc{M}_{v_0,p_0}$ for all $t \geq 0$, so a density-wave convects while maintaining its initial constant velocity and pressure. For a numerical semidiscretization in conservative variables $\bu_i = [ \rho_i \,\,\, (\rho v)_i \,\,\, e_i]^\T$, at each node $i$ this implies
\begin{equation} \label{eq:pep_derivation1}
    \der[(\rho v)_i]{t} = v_0 \der[\rho_i]{t} , \qquad \text{and} \qquad
    \der[e_i]{t} = \frac{v_0^2}{2} \der[\rho_i]{t} .
\end{equation}
Consider now the flux-differencing semidiscretization~\eqref{eq:flux-differencing-strong-form} with a constant $\{v,p\}=\{v_0,p_0\}$.
Substituting~\eqref{eq:flux-differencing-strong-form} into~\eqref{eq:pep_derivation1}
gives
\[
    \sum_{j=1}^{N_{\mathrm n}}\mat D_{ij}
    \left(\fnc{F}_{\rho v}^{\star}-v_0\fnc{F}_{\rho}^{\star}\right)=0,\qquad \text{and} \qquad
    \sum_{j=1}^{N_{\mathrm n}}\mat D_{ij}
    \left(\fnc{F}_{e}^{\star}-\frac{v_0^2}{2}\fnc{F}_{\rho}^{\star}\right)=0,
\]
where the two-point fluxes are evaluated at $(\bu_i, \bu_j)$.
For equal states \mbox{$\bu_i = \bu_j$}, consistency requires the terms in brackets to be $p_0$ and $\gamma p_0v_0/(\gamma-1)$, respectively. Both sums then vanish by $\mat D\vec 1=\vec 0$.
Conversely, if both sums vanish for arbitrary pairs $(\bu_i, \bu_j) \in \fnc{M}_{v_0,p_0}$, then one can show that the terms in brackets must equal the same constants~\cite{ranocha2022preventing}. This leads to the following definition.

\begin{definition}[Definition 3 of \cite{ranocha2022preventing}] \label{defn:pep}
    A symmetric, consistent two-point flux is pressure equilibrium preserving (PEP) for the Euler equations if when restricted to the density-wave manifold $\fnc{M}_{v_0,p_0}$, it satisfies
    \begin{equation}
        \fnc{F}_{\rho v}^{\star}
        =v_0\fnc{F}_{\rho}^{\star}+p_0,
        \qquad
        \fnc{F}_{e}^{\star}
        =\frac{v_0^2}{2}\fnc{F}_{\rho}^{\star}
            +\frac{\gamma}{\gamma-1}p_0v_0.
        \label{eq:euler-pep-condition}
    \end{equation}
\end{definition}

\subsection{A survey of two-point Euler fluxes} \label{sec:euler-two-point-fluxes}

We now collect several two-point fluxes for the one-dimensional compressible Euler equations, emphasizing their respective EC, KEP, and PEP properties, and whenever possible, grouping them into related families. It will be useful to split the total energy flux into internal and kinetic energy convective fluxes plus a pressure-work part,
\[
\fnc{F}_e = \fnc{F}_e^{\mathrm{(int)}} + \fnc{F}_e^{\mathrm{(kin)}} + \fnc{F}_e^{(p)}, \qquad
 \fnc{F}_e^{\mathrm{(int)}} \defn \rho v \varepsilon , \qquad 
 \fnc{F}_e^{\mathrm{(kin)}} \defn \tfrac{1}{2} \rho v^3 ,
\]
where $\varepsilon \defn \frac{p}{(\gamma-1)\rho}$ is the specific internal energy. In addition to the arithmetic mean~\eqref{eq:arithmetic_mean}, we also introduce the logarithmic mean
\[
\mean{a}_{\log}^{ij} \defn (a_j-a_i)/(\log a_j-\log a_i) , \quad i \neq j , \qquad \mean{a}_{\log}^{ij} \defn a_i , \quad i = j,
\] 
the geometric mean
\[ 
\mean{a}_{\mathrm{geom}}^{ij}=\sqrt{a_i a_j},
\]
the product mean
\[
\mean{ab}_{\mathrm{prod}}^{ij} \defn (a_i b_j+a_jb_i)/2,
\] 
the harmonic mean
\[
\mean{a}_{\mathrm{harm}}^{ij} \defn \frac{2 a_i a_j}{(a_i+a_j)},
\]
and the dual-log mean 
\[
\mean{a}_{\mathrm{d-log}} \defn \mean{1/a}_{\mathrm{log}}^{-1}.
\]

The simplest two-point flux is the central flux $\vecfnc{F}^\star_{\mathrm{central}} \defn \mean{\vecfnc{F}}$.
It is PEP but neither KEP nor EC. In~\cite{gassner_stability_2022} it was argued that the central flux is the only flux that prevents unphysical perturbation growth, though this view was later challenged in~\cite{bercik_local_stability}. In the following sections, we will explore unphysical perturbation growth in the context of the density-wave problem. For now, we instead introduce several other popular two-point fluxes. 
Although we present only the two-point flux form, many of these fluxes can also be expressed in split form, which can be more convenient for implementation~\cite{pirozzoli2010,gassner2016split,demichele2024novel}.

\paragraph{Product-mean KEP family:}
The following is a useful representation of KEP fluxes:
\begin{equation}
    \vecfnc{F}_{\mathrm{prodKEP}}^{\star}
    \defn\begin{bmatrix}
        \fnc{F}_{\rho}^{\star}\\
        \mean{v}\fnc{F}_{\rho}^{\star}+\mean{p}\\
        \fnc{F}_{e}^{\star\mathrm{(int)}}
        +\dfrac{1}{2}\fnc{F}_{\rho}^{\star}\mean{v^2}_{\mathrm{prod}}
        +\mean{p\mathbin{\cdot}v}_{\mathrm{prod}}
    \end{bmatrix}.
    \label{eq:euler-product-mean-family}
\end{equation}
Here $\fnc{F}_{\rho}^{\star}$ and $\fnc{F}_{e}^{\star\mathrm{(int)}}$ are some symmetric, consistent approximations of the density and internal energy fluxes, respectively. Every member is KEP, and furthermore PEP when
\begin{equation}
    \left.\fnc{F}_{e}^{\star\mathrm{(int)}}
    \right|_{\mathcal{M}_{v_0,p_0}}
    =\frac{p_0v_0}{\gamma-1}.
    \label{eq:euler-product-mean-pep-condition}
\end{equation}
Strictly speaking, any consistent total energy flux $\fnc{F}_e^{\star}$ can be written as in \eqref{eq:euler-product-mean-family} by setting $\fnc{F}_{e}^{\star\mathrm{(int)}}$ appropriately. Consequently, any KEP flux can be written as in \eqref{eq:euler-product-mean-family}. We therefore refine this representation below. 

Many common fluxes can be viewed as a specialization of \eqref{eq:euler-product-mean-family} through the following choice:
\begin{equation}
    \vecfnc{F}_{p\mathrm{-prodKEP}}^{\star}
    \defn\begin{bmatrix}
        \mean{\rho}_{\rho}\mean{v}\\
        \mean{\rho}_{\rho}\mean{v}^{2}+\mean{p}\\
        \tfrac{1}{\gamma-1}\mean{p}_{p}\mean{v}
        +\dfrac{1}{2}\mean{\rho}_{\rho}\mean{v}
            \mean{v^2}_{\mathrm{prod}}
        +\mean{p\mathbin{\cdot}v}_{\mathrm{prod}}
    \end{bmatrix}.
    \label{eq:euler-p-product-mean-family}
\end{equation}
This ``pressure product-mean'' family is KEP and PEP for any symmetric, consistent means $\mean{\cdot}_{\rho}$ and $\mean{\cdot}_p$. For example, taking arithmetic means gives Shima \etal's ``KEEP-PE'' flux~\cite{shima2021preventing}.

By instead keeping the density and internal energy separated in $\fnc{F}_{e}^{\star\mathrm{(int)}}$, we obtain
\begin{equation}
    \vecfnc{F}_{\mathrm{s-prodKEP}}^{\star}
    \defn\begin{bmatrix}
        \mean{\rho}_{\rho}\mean{v}\\
        \mean{\rho}_{\rho}\mean{v}^{2}+\mean{p}\\
        \mean{\rho}_{\rho}\mean{\varepsilon}_{\varepsilon}\mean{v}
        +\dfrac{1}{2}\mean{\rho}_{\rho}\mean{v}
            \mean{v^2}_{\mathrm{prod}}
        +\mean{p\mathbin{\cdot}v}_{\mathrm{prod}}
    \end{bmatrix},
    \label{eq:euler-dual-mean-family}
\end{equation}
the ``separated product-mean'' family. These fluxes are KEP, but PEP if and only if $\mean{\cdot}_{\rho}$ and $\mean{\cdot}_{\varepsilon}$ satisfy
$\mean{\rho}_{\rho}\mean{1/\rho}_{\varepsilon}=1$ on the density-wave manifold. This idea of \emph{dual} means was explored in \cite{demichele2024novel}, identifying several KEP and PEP fluxes. For example, choosing $\mean{\cdot}_{\rho}=\mean{\cdot}$ and $\mean{\cdot}_{\varepsilon}=\mean{\cdot}_{\mathrm{harm}}$ gives the $N=0$ member of the asymptotically entropy-conservative flux of~\cite{demichele2024novel}. Higher-order members also fall into the separated product-mean family. Choosing instead $\mean{\cdot}_{\rho}=\mean{\cdot}_{\mathrm{harm}}$ and $\mean{\cdot}_{\varepsilon}=\mean{\cdot}$ gives the ``KEEP-H'' class of~\cite{deMichele2023asymptotically}. Since $\mean{a}_{\mathrm{geom}} \mean{b}_{\mathrm{geom}} = \mean{ab}_{\mathrm{geom}}$, using the geometric means for both $\mean{\cdot}_{\rho}$ and $\mean{\cdot}_{\varepsilon}$ recovers a scheme that is also a member of the $\vecfnc{F}_{p\mathrm{-prodKEP}}^{\star}$ family~\eqref{eq:euler-p-product-mean-family}. Perhaps most notably in this family is the choice
$\mean{\cdot}_{\rho}=\mean{\cdot}_{\log}$ and $\mean{\cdot}_{\varepsilon}=\mean{\cdot}_{\mathrm{d-log}}$, which gives Ranocha's EC, KEP, and PEP flux
\cite{ranocha2018comparison,ranocha2020entropy}. Under the additional requirement that the mass flux $\fnc{F}_{\rho}^{\star}$ be independent of pressure, Ranocha's flux is the unique flux satisfying all three of these properties~\cite{ranocha2022preventing}.

An example of this family that is not PEP is the ``KEEP'' flux of Kuya \etal~\cite{kuya2018kinetic}, which sets $\mean{\cdot}_{\rho}=\mean{\cdot}$ and $\mean{\cdot}_{\varepsilon}=\mean{\cdot}$ and therefore does not satisfy \eqref{eq:euler-product-mean-pep-condition}, since in general $\mean{a}\mean{1/a} \neq 1$.

\paragraph{Pressure arithmetic-mean KEP family:} A distinct class of KEP fluxes (which we distinguish from \eqref{eq:euler-product-mean-family} even though, strictly speaking, it is itself a subfamily) from those above is obtained by combining the pressure-work and internal energy fluxes through arithmetic means,
\begin{equation}
    \vecfnc{F}_{p\mathrm{-arithKEP}}^{\star}
    \defn\begin{bmatrix}
        \mean{\rho}_{\rho}\mean{v}\\
        \mean{\rho}_{\rho}\mean{v}^{2}+\mean{p}\\
        \dfrac{\gamma}{\gamma-1}\mean{p}\mean{v}
        +\dfrac{1}{2}\mean{\rho}_{\rho}\mean{v}\mean{v^2}
    \end{bmatrix},
    \label{eq:euler-mkep-family}
\end{equation}
which is again both KEP and PEP. The choice $\mean{\cdot}_{\rho}=\mean{\cdot}$ recovers the ``mKEP'' modified KEP
flux of Singh and Chandrashekar~\cite{singh2021}, designed to also conserve the acoustic energy~\eqref{eq:density-wave-acoustic-norm-conservation} under linearization.

\paragraph{Other common split forms.}
Finally, we list here a few commonly used fluxes that do not fit into any of the families listed above. 
The two-point flux of Ducros~\etal~\cite{ducros2000}, which uses the quadratic splitting of Blaisdell \etal~\cite{blaisdell1996}, is
\begin{equation}
    \vecfnc{F}_{\mathrm{D}}^{\star}
    \defn\begin{bmatrix}
        \mean{\rho}\mean{v}\\
        \mean{\rho v}\mean{v}+\mean{p}\\
        \mean{e}\mean{v}+\mean{p}\mean{v}
    \end{bmatrix}.
    \label{eq:euler-ducros-flux}
\end{equation}
It is PEP but not KEP. By contrast, the cubic split form introduced by Kennedy and Gruber
\cite{kennedyGruber2008} is
\begin{equation}
    \vecfnc{F}_{\mathrm{KG}}^{\star}
    \defn\begin{bmatrix}
        \mean{\rho}\mean{v}\\
        \mean{\rho}\mean{v}^{2}+\mean{p}\\
        \mean{\rho}\mean{e/\rho}\mean{v}+\mean{p}\mean{v}
    \end{bmatrix}.
    \label{eq:euler-kennedy-gruber-flux}
\end{equation}
It is KEP but not PEP. If one forces \eqref{eq:euler-kennedy-gruber-flux} to be written in the general form of \eqref{eq:euler-product-mean-family}, one obtains the unwieldy expression
$
    \fnc{F}_{e,\mathrm{KG}}^{\star\mathrm{(int)}}
    =
    \mean{\rho}\mean{\varepsilon}\mean{v}
    +\frac{1}{2}\mean{\rho}\mean{v}
    \left(
        \mean{v^2}-\mean{v^2}_{\mathrm{prod}}
    \right)
    +\mean{p}\mean{v}
    -\mean{p\mathbin{\cdot}v}_{\mathrm{prod}}.
$
Two other commonly used KEP fluxes are those of Jameson~\cite{jameson2008kinetic} (written in flux form by Pirozzoli~\cite{pirozzoli2010}), which is not
PEP, and that of Morinishi~\cite{morinishi2010skew}, which is PEP. We refer to \cite{gassner2016split} for their explicit forms.

Finally, we introduce Chandrashekar's EC flux~\cite{chandrashekar2013},
\begin{equation}
    \vecfnc{F}_{\mathrm{Ch}}^{\star}
    \defn\begin{bmatrix}
        \mean{\rho}_{\log}\mean{v}\\
        \mean{\rho}_{\log}\mean{v}^{2}
            +\dfrac{\mean{\rho}}{\mean{\rho/p}}\\
        \dfrac{\mean{\rho}_{\log}}{\mean{1/\varepsilon}_{\log}}\mean{v}
        +\dfrac{1}{2}\mean{\rho}_{\log}\mean{v}
            \mean{v^2}_{\mathrm{prod}}
        +\dfrac{\mean{\rho}\mean{v}}{\mean{\rho/p}}
    \end{bmatrix}.
    \label{eq:euler-chandrashekar-flux}
\end{equation}
It is PEP, but not KEP since its pressure flux is $\mean{\rho} / \mean{\rho / p}$ instead of $\mean{p}$. We also omit the commonly used Ismail--Roe flux~\cite{ismailRoe2009} due to its lengthy presentation. It is both EC and PEP, but is not KEP. Furthermore, it has the uncommon property that its mass flux $\fnc{F}_{\rho}^{\star}$ depends on pressure.

\section{Perturbation growth away from vacuum}
\label{sec:away-from-vacuum}

In this section we explore unphysical perturbation growth in the flux-differencing semidiscretizations~\eqref{eq:flux-differencing-strong-form} under the various two-point fluxes introduced in \S\ref{sec:euler-two-point-fluxes}. As discussed in~\cite{bercik_local_stability}, since the semidiscretization Jacobian $\mat J(\bu)$ resulting from the linearization of the right-hand side of~\eqref{eq:flux-differencing-strong-form} is time-varying, the instantaneous eigenvalues $\lambda(\mat J(\bu(t)))$ in general do not accurately describe the evolution of perturbations. Following~\cite{bercik_local_stability}, we therefore employ Floquet analysis to correctly study perturbation growth, where the Floquet exponents $\mu(\mat{\Psi}(T))$ of the monodromy matrix $\mat{\Psi}(T)$, \ie the one-period linearized evolution operator, characterize sustained perturbation growth in time-periodic problems. These Floquet exponents can be understood as the eigenvalues of the semidiscrete co-moving frame $\fnc{A}_\mathrm{dw}$ in~\eqref{eq:density-wave-full-generator}, up to additive shifts of $\mu + 2 \pi i k / T$, $k \in \mathbb{Z}$. Then according to~\eqref{eq:spectrum-density-wave}, they should be purely imaginary, indicating no sustained exponential perturbation growth.

\subsection{Initial numerical experiments away from vacuum} \label{sec:floquet-euler_initial}

We first apply Floquet analysis to the density-wave problem~\eqref{eq:density-wave-problem} in a regime far from vacuum so that we can avoid the conditioning issues resulting from the inaccuracy of the logarithmic mean at near-vacuum states~\cite{bercik_local_stability}. To avoid fortuitous symmetry cancellations, we use the skewed sinusoidal density profile 
\begin{equation}\label{eq:away-density-profile}
    \rho(x,0) = r(x) = 2 +
\sum_{k=1}^{n}
\frac{\binom{2n}{n-k}}{\binom{2n}{n}\,k}
\sin\!\left( k \left(
\frac{\pi (x+L)}{L} + 4
\right) \right), 
\end{equation}
with $n=5$, and set $L=1$, $v_0 = 0.1$, and $p_0 = 20$. 
We consider the flux-differencing scheme~\eqref{eq:flux-differencing-strong-form} with either the Ranocha or Chandrashekar EC fluxes introduced in \S\ref{sec:euler-two-point-fluxes} and numerically approximate the Floquet exponents $\mu$ using the exponential midpoint method described in~\cite[Appendix~E]{bercik_local_stability}. To be consistent with the perturbation dynamics of the continuous problem, we expect purely imaginary Floquet exponents, up to small numerical errors that converge to zero with mesh refinement. These errors are a result of employing the time-periodic exact solution $\vecfnc{U}(\bx,t)$ as the baseflow in place of the only approximately time-periodic numerical solution $\bu(t)$~\cite{bercik_local_stability}. 

\begin{figure}[t]
    \centering
    \captionsetup[subfigure]{justification=centering,singlelinecheck=false}

    \begin{subfigure}[t]{0.377\linewidth}
        \includegraphics[width=\linewidth,
        trim={10 10 10 10},clip]{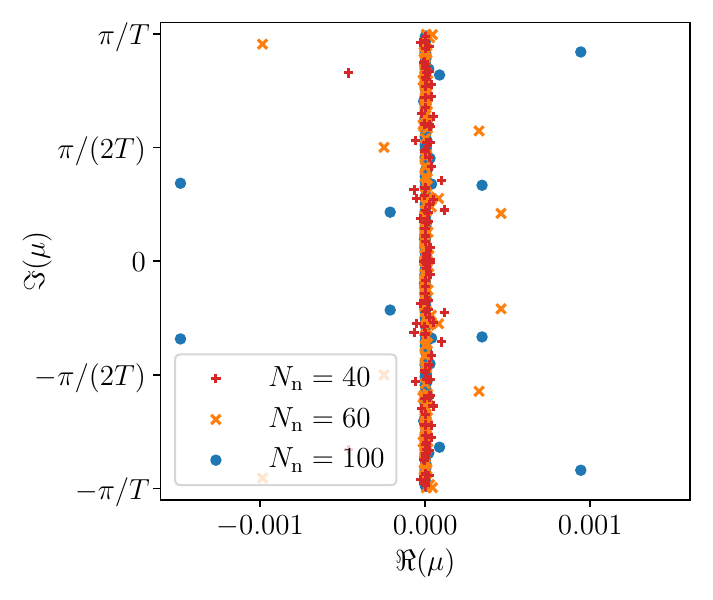}
    \end{subfigure}%
    \hspace{0.008\linewidth}%
    \begin{subfigure}[t]{0.303\linewidth}
        \includegraphics[width=\linewidth,
        trim={73 10 10 10},clip]{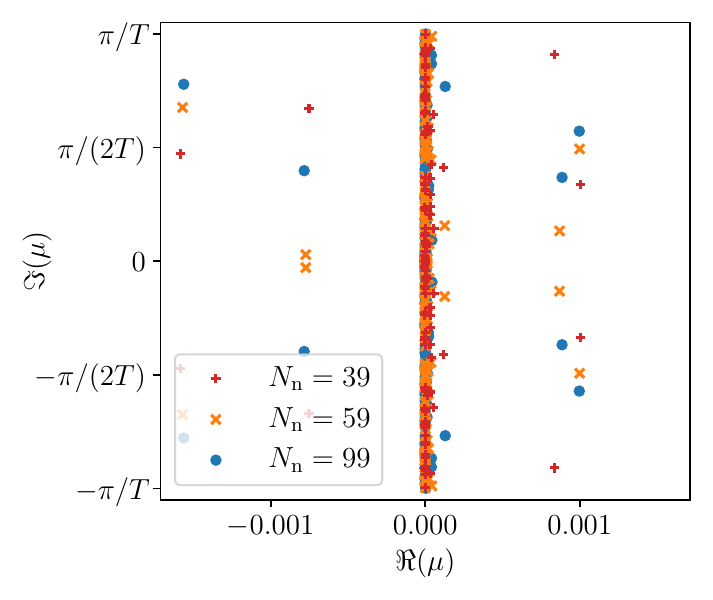}
    \end{subfigure}%
    \hspace{0.008\linewidth}%
    \begin{subfigure}[t]{0.303\linewidth}
        \includegraphics[width=\linewidth,
        trim={73 10 10 10},clip]{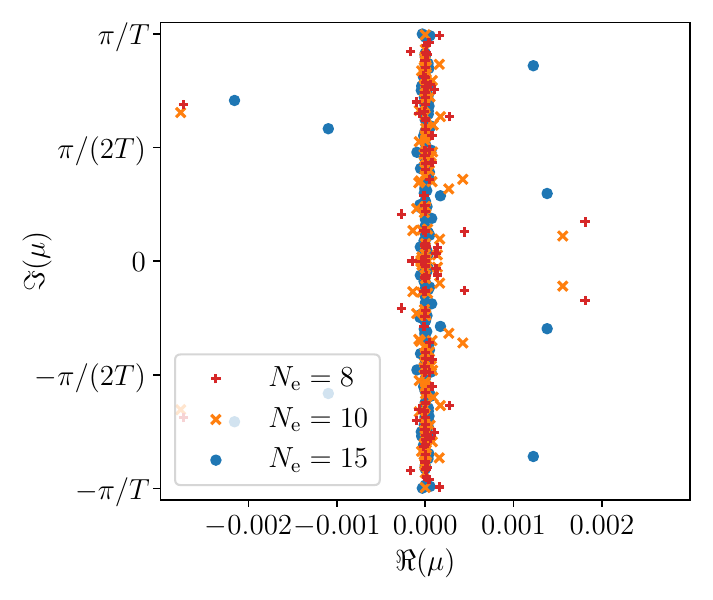}
    \end{subfigure}

    \vspace{0.5em}

    \begin{subfigure}[t]{0.377\linewidth}
        \includegraphics[width=\linewidth,
        trim={10 10 10 10},clip]{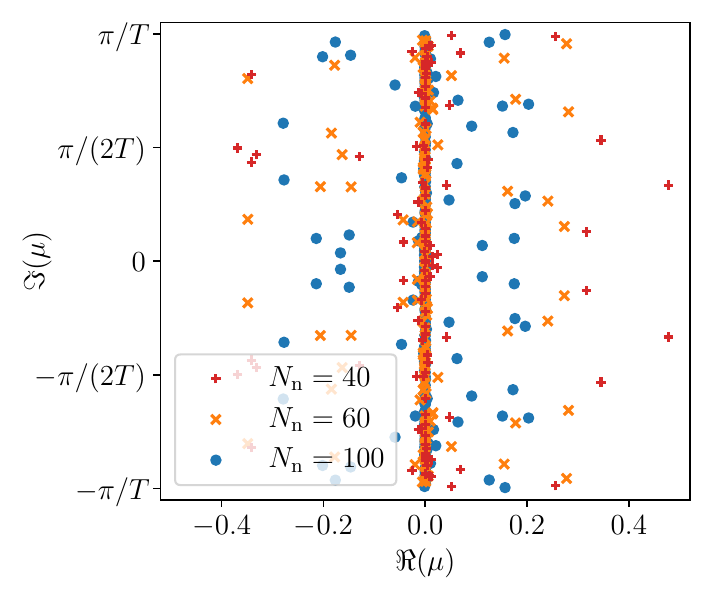}
        \caption{CSBP $p=4$}
        \label{fig:floquet2}
    \end{subfigure}%
    \hspace{0.008\linewidth}%
    \begin{subfigure}[t]{0.303\linewidth}
        \includegraphics[width=\linewidth,
        trim={73 10 10 10},clip]{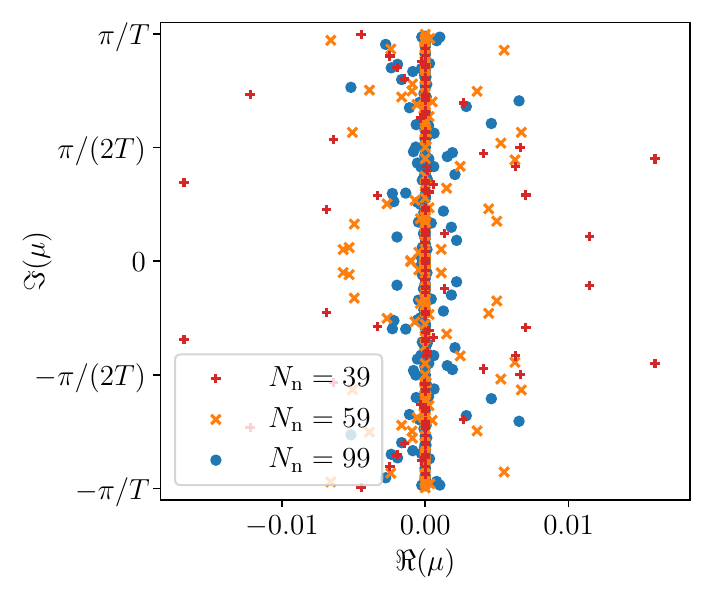}
        \caption{Circulant 8\textsuperscript{th}-order}
        \label{fig:floquet3}
    \end{subfigure}%
    \hspace{0.008\linewidth}%
    \begin{subfigure}[t]{0.303\linewidth}
        \includegraphics[width=\linewidth,
        trim={73 10 10 10},clip]{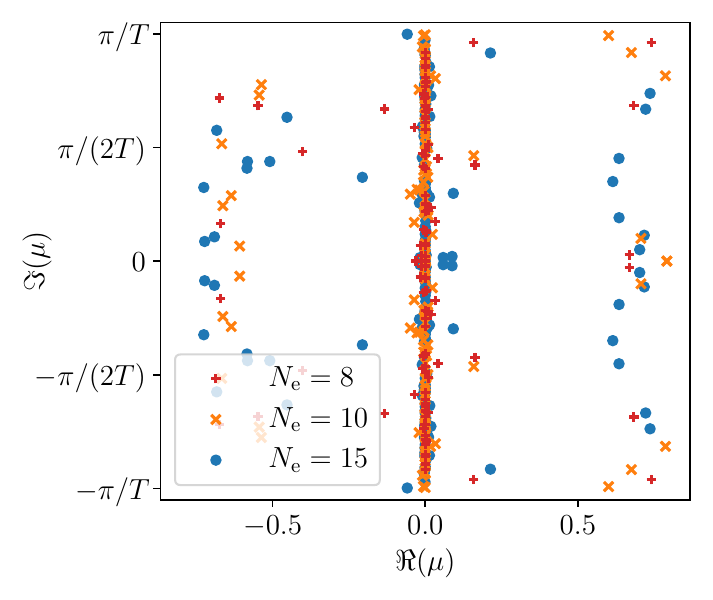}
        \caption{LGL $p=4$}
        \label{fig:floquet4}
    \end{subfigure}

    \caption{Floquet exponents for one period of the flux-differencing scheme~\eqref{eq:flux-differencing-strong-form} applied to the density-wave problem~\eqref{eq:density-wave-problem} with either the Ranocha (top row) or Chandrashekar (bottom row) two-point EC fluxes and various operators. No interface or volume dissipation is used. Note the varying $x$-axes.}
    \label{fig:floquet_euler}
\end{figure}

Figure~\ref{fig:floquet_euler} shows the Floquet exponents for three representative semidiscretizations. We use single-block degree $p=4$ classical SBP (CSBP) operators with $N_{\mathrm n}=40,60,100$ nodes, an eighth-order circulant central finite-difference operator with $N_{\mathrm n}=39,59,99$ to match the interior of the CSBP operators, and degree $p=4$ Legendre--Gauss--Lobatto (LGL) operators with $N_{\mathrm e}=8,10,15$ elements. Only non-dissipative EC interface SATs are used.
In contrast to the Floquet analysis performed in~\cite{bercik_local_stability} for flux-differencing discretizations of the linear advection equation, both EC fluxes produce Floquet exponents with positive real parts indicating sustained unphysical perturbation growth. While the Ranocha flux exhibits small perturbation growth rates, typically on the order of $\Re(\mu) \sim 10^{-3}$, implying that perturbations only grow at a rate of up to $e^{(\max \Re(\mu))T} \approx 2 \%$ per period, the Chandrashekar flux exhibits significantly larger growth rates, with $\Re(\mu) \sim 0.5$, implying that perturbations grow at a rate of up to $e^{(\max \Re(\mu))T} \approx 2,200,000\%$ per period. 
Similar results (shown later in \figref{fig:floquet_euler2}) can also be obtained for other two-point fluxes that do not employ logarithmic means, such as the KEEP flux of Kuya~\etal By contrast, some other two-point fluxes do exhibit purely imaginary Floquet exponents, including the central flux and the KEEP-PE flux of Shima~\etal 
No clear pattern emerges, however, between the three properties of EC, KEP, and PEP and the presence of unphysical perturbation growth. 

\begin{table}[t]
\centering
\caption{Largest real part of the Floquet exponents
for the CSBP and LGL semidiscretizations in \figref{fig:floquet_euler}, either with or without interface dissipation.}
\label{tab:floquet_comparison}
\small
\setlength{\tabcolsep}{4pt}
\begin{tabular}{llcccc}
& &
\multicolumn{2}{c}{Ranocha}
& \multicolumn{2}{c}{Chandrashekar} \\
\cmidrule(lr){3-4} \cmidrule(lr){5-6}
& & No dissipation & Interface diss.
& No dissipation & Interface diss. \\
\midrule
\multirow{3}{*}{CSBP $p=4$}
& $N_\mathrm{n}=40$  & $1.2 \times 10^{-4}$ & $1.5 \times 10^{-7}$ & $4.8 \times 10^{-1}$ & $8.1 \times 10^{-3}$ \\
& $N_\mathrm{n}=60$  & $4.6 \times 10^{-4}$ & $2.3 \times 10^{-8}$ & $2.8 \times 10^{-1}$ & $4.4 \times 10^{-3}$ \\
& $N_\mathrm{n}=100$ & $9.4 \times 10^{-4}$ & $4.7 \times 10^{-9}$ & $2.0 \times 10^{-1}$ & $6.8 \times 10^{-2}$ \\
\addlinespace
\multirow{3}{*}{LGL $p=4$}
& $N_\mathrm{e}=8$  & $1.8 \times 10^{-3}$ & $2.6 \times 10^{-7}$ & $7.4 \times 10^{-1}$ & $2.5 \times 10^{-7}$ \\
& $N_\mathrm{e}=10$ & $1.6 \times 10^{-3}$ & $8.8 \times 10^{-8}$ & $7.9 \times 10^{-1}$ & $8.1 \times 10^{-8}$ \\
& $N_\mathrm{e}=15$ & $1.4 \times 10^{-3}$ & $2.4 \times 10^{-8}$ & $7.4 \times 10^{-1}$ & $5.7 \times 10^{-9}$ \\
\bottomrule
\end{tabular}
\end{table}

One of the main results in~\cite{bercik_local_stability} was the observation that unphysical perturbation growth is often amplified by the presence of modified boundary stencils (such as in CSBP operators) and can therefore be mitigated by including interface dissipation.
In Table~\ref{tab:floquet_comparison} we thus report the largest real parts of the Floquet exponents from the experiments in \figref{fig:floquet_euler} alongside similar discretizations that include the matrix interface dissipation of \cite{Winters2017}. 
For the Ranocha flux, interface dissipation reduces the positive real parts of the Floquet exponents to negligibly small values. For the Chandrashekar flux with LGL operators and many interfaces, the interface dissipation similarly sufficiently suppresses unphysical perturbation growth. 
However, for the Chandrashekar flux with CSBP operators and only a single interface, the unphysical perturbation growth rate can remain non-negligible.
While additionally including a small amount of volume dissipation using the framework of~\cite{bercik_dissipation} can ``fix'' this problem, it remains desirable to understand the nature of these linear instabilities and why some non-central fluxes, such as the Shima \etal flux, are able to avoid them altogether even without any interface or volume dissipation.

A significant clue is provided by explicitly simulating the perturbation growth. We use the Chandrashekar flux as it exhibited much larger linear instabilities compared to the Ranocha flux. Once again following~\cite{bercik_local_stability}, we run two separate simulations for the non-dissipative discretization~\eqref{eq:flux-differencing-strong-form}. First we solve for the initial condition~\eqref{eq:away-density-profile} to obtain a baseflow solution $\bu_0(t)$, and then we solve again with a perturbed initial condition to obtain $\tilde{\bu} = \bu_0 + \bu_1$, where $\bu_1(\bx,0)$ is taken as the largest unstable Floquet mode, \ie the largest unstable eigenvector of the monodromy matrix $\mat{\Psi}(T)$, normalized to have an initially small norm of $10^{-10}$. By subtracting the two solutions, we track the growth of the perturbation $\bu_1(t) = \tilde{\bu}(t) - \bu_0(t)$.
We use standard fourth-order Runge--Kutta time integration with a timestep small enough to ensure that the temporal error is negligible.
Using the $\mat{H}$-norm $\norm{\vec{\phi}}_\Hnrm^2 \defn \vec{\phi}^\T \mat{H} \vec{\phi}$, we track the baseflow density $\vec{\rho}_0$,  the density perturbation $\vec{\rho}_1$, the perturbed solution density error $\vecfnc{E}_\rho \defn \tilde{\vec{\rho}} - r(\bx - v_0 t)$, and the acoustic energy~\eqref{eq:density-wave-acoustic-norm-conservation}, which we define discretely as
\begingroup
\setlength{\abovedisplayskip}{\abovedisplayshortskip}
\begin{equation} \label{eq:acoustic_energy}
\begin{gathered}
\norm{\vec{q}_1}_{\mathrm{ac},\Hnrm}^2 \defn
    \sum_{i=1}^{N_{\mathrm n}} \Hnrm_{ii} \left(
        \rho_{0,i} v_{1,i}^2+ \frac{p_{1,i}^2}{\gamma p_{0,i}} \right)
    , \\
    \vec{v}_1 = \frac{(\vec{\rho} \vec{v})_1 - \vec{v}_0 \vec{\rho}_1}{\vec{\rho}_0}, \qquad
    \vec{p}_1 = (\gamma-1)\left(\vec{e}_1 - \vec{\rho}_0 \vec{v}_0 \vec{v}_1 - \tfrac{1}{2} \vec{v}_0^2 \vec{\rho}_1\right),
\end{gathered}
\end{equation}
\endgroup
where the subscript $0$ indicates a baseflow component, and the subscript $1$ indicates a perturbation component. 

\begin{figure}[tp]
    \centering
    \captionsetup[subfigure]{justification=centering,singlelinecheck=false}

    \begin{subfigure}[t]{\textwidth}
        \centering
        \includegraphics[width=0.94\linewidth,
        trim={6 8 6 8},clip]{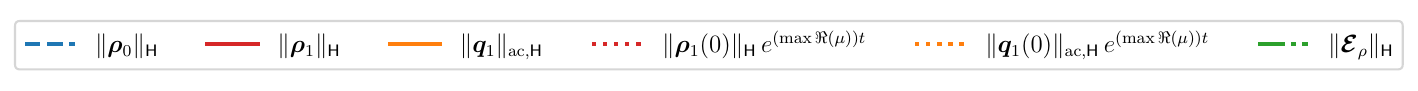}
    \end{subfigure}
    \vspace{-1em}

    \begin{subfigure}[t]{0.32\textwidth}
        \centering
        \includegraphics[width=\linewidth, trim={12 12 10 8}, clip]{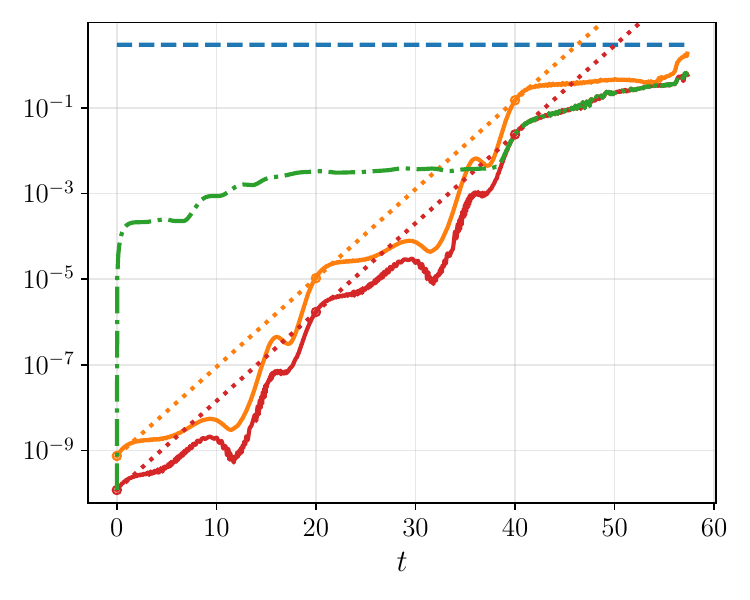}
        \caption{CSBP $p=4$, $N_{\mathrm{n}}=40$, $\max \Re{(\mu)} = 4.8 \times 10^{-1}$}
        \label{fig:euler_perturbation_growth1}
    \end{subfigure}
    \hfill
    \begin{subfigure}[t]{0.32\textwidth}
        \centering
        \includegraphics[width=\linewidth, trim={12 12 10 8}, clip]{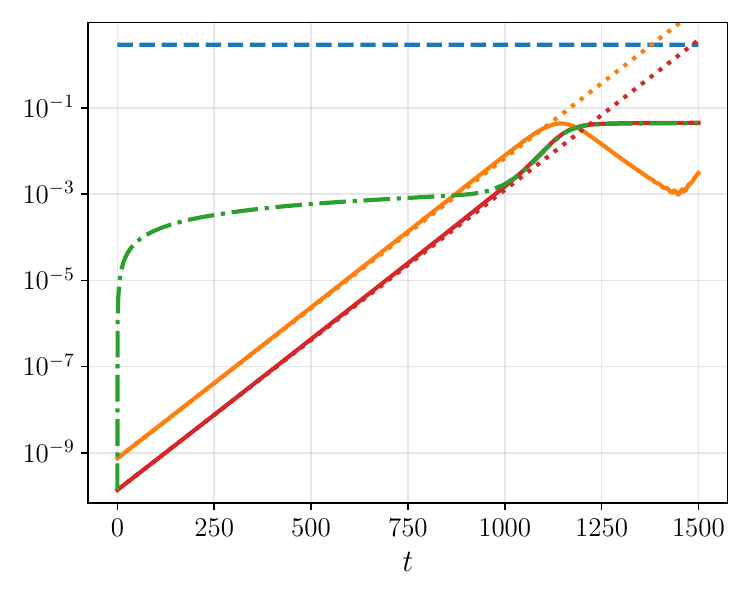}
        \caption{Circulant 8\textsuperscript{th}-order, $N_{\mathrm{n}}=39$, $\max \Re{(\mu)} = 1.6 \times 10^{-2}$}
        \label{fig:euler_perturbation_growth2}
    \end{subfigure}
    \hfill
    \begin{subfigure}[t]{0.32\textwidth}
        \centering
        \includegraphics[width=\linewidth, trim={12 12 10 8}, clip]{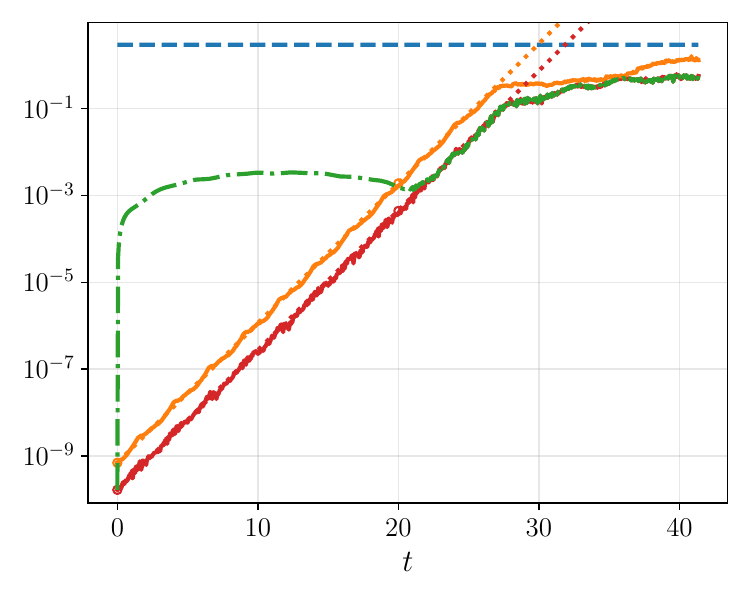}
        \caption{LGL $p=4$, $N_{\mathrm{e}}=8$, $\max \Re{(\mu)} = 7.4 \times 10^{-1}$}
        \label{fig:euler_perturbation_growth3}
    \end{subfigure}

    \caption{Baseflow density norm $\norm{\vec{\rho}_0}_\Hnrm$, perturbation density norm $\norm{\vec{\rho}_1}_\Hnrm$, square root of the perturbation acoustic energy $\norm{\vec{q}_1}_{\mathrm{ac},\Hnrm}$, and the density error $\norm{\vecfnc{E}_\rho}_\Hnrm$ of the perturbed simulation for the EC Chandrashekar flux-differencing scheme with the largest unstable Floquet mode added as a perturbation.}
    \label{fig:euler_perturbation_growth}
\end{figure}

In each case plotted in \figref{fig:euler_perturbation_growth}, we observe the perturbation growing at the rate predicted by the Floquet analysis until the perturbation is no longer small relative to the baseflow, at which point the nonlinear dynamics become significant. In Figures~\ref{fig:euler_perturbation_growth1} and~\ref{fig:euler_perturbation_growth3} for CSBP and LGL operators, respectively, this culminates in large numerical errors that saturate the solution error within only two periods. These perturbation-driven errors result in large oscillations that eventually trigger positivity errors. For the circulant operator in \figref{fig:euler_perturbation_growth2}, the perturbation growth is much slower, though after 50 periods the solution error is again saturated. 
A key observation of these simulations is that the perturbation growth is tracked closely by the acoustic energy, which should be conserved. 
Since we showed in \S\ref{sec:linearized-density-wave} that the acoustic energy bound~\eqref{eq:density-wave-acoustic-bound} implies a bound on the Floquet exponents, we can argue that this observed perturbation growth is a direct consequence of the discrete schemes failing to conserve the acoustic energy. In the following section, we introduce corrections to the EC two-point fluxes that restore discrete acoustic-energy conservation and therefore eliminate sustained unphysical perturbation growth for this problem.

\subsection{Discrete acoustic-energy conservation}
\label{sec:discrete-acoustic-energy-conservation}

Here we explicitly linearize the flux-differencing discretization~\eqref{eq:flux-differencing-strong-form} about a baseflow $\bu_0$. We set $\bu = \bu_0 + \bu_1$ with perturbation $\bu_1$, where $\abs{\bu_1} \ll \abs{\bu_0}$.
The two-point flux is also linearized by introducing its first variation $\delta \vecfnc F^\star_{ij}$ as follows,
\begin{equation}
\begin{gathered}
\vecfnc F^\star(\vec u_i,\vec u_j) \approx 
\vecfnc F^\star(\vec u_{0,i},\vec u_{0,j}) 
+ \delta \vecfnc F^\star_{ij}, \\
\delta \vecfnc F^\star_{ij} \defn
\partial_1\vecfnc F^\star(\vec u_{0,i},\vec u_{0,j})\vec u_{1,i}+\partial_2\vecfnc F^\star(\vec u_{0,i},\vec u_{0,j})\vec u_{1,j},
\label{eq:dw-eq:pair_flux_first_variation}
\end{gathered}
\end{equation}
where $\partial_1\vecfnc F^\star$ and $\partial_2\vecfnc F^\star$ are the partial derivatives with respect to the first and second conservative state arguments, respectively. 
The linearization of~\eqref{eq:flux-differencing-strong-form} is therefore
\begin{equation}
\der[\bu_{1,i}]{t}+2\sum_{j=1}^{N_n}\mat D_{ij} \delta\vecfnc{F}_{ij}^\star=0 .
    \label{eq:linearization-flux-differencing}
\end{equation}

We distinguish here the conservative perturbation variables
\[
    \bu_1 = \left[ \vec{\rho}_1 \,\,\, (\vec{\rho} \vec{v})_1 \,\,\, \vec{e}_1 \right]^\T
\]
from the primitive perturbation $\vec{q}_1$, where $\vec{v}_1$ and $\vec{p}_1$ are calculated as in~\eqref{eq:acoustic_energy}. More explicitly, the two are related by the following linear transformation:
\begin{equation*}
    \begin{bmatrix}
        \rho_{1,i} \\
        \rho_{0,i} v_{1,i} \\
        p_{1,i}
    \end{bmatrix} = 
    \begin{bmatrix}
        1 & 0 & 0 \\
        -v_{0,i} & 1 & 0 \\
        \tfrac{1}{2} (\gamma-1) v_{0,i}^2 & -(\gamma-1) v_{0,i} & \gamma-1 
    \end{bmatrix}
    \begin{bmatrix}
        \rho_{1,i} \\
        (\rho v)_{1,i} \\
        e_{1,i}
    \end{bmatrix} .
\end{equation*}
Since the acoustic energy is conserved along the density-wave manifold $\fnc{M}_{v_0,p_0}$, we first restrict to $\fnc{M}_{v_0,p_0}$ by taking $v_0$ and $p_0$ to be constant. Therefore, the above transformation matrix is constant in both space and time, and can be used to obtain discrete evolution equations directly in terms of the perturbation variables. The linearization~\eqref{eq:linearization-flux-differencing} expressed in primitive variables becomes
\begin{equation}
\der{t} \begin{bmatrix}
        \rho_{1,i} \\
        \rho_{0,i} v_{1,i} \\
        p_{1,i}
    \end{bmatrix} + 2\sum_{j=1}^{N_n}\mat D_{ij} 
    \begin{bmatrix}
        \delta\fnc F_{\rho,ij}^\star \\
        \delta \fnc F_{\rho v,ij}^\star-v_0\delta\fnc F_{\rho,ij}^\star \\
        (\gamma-1) \left( \delta\fnc F_{e,ij}^\star-v_0\delta\fnc F_{\rho v,ij}^\star+\tfrac12v_0^2\delta\fnc F_{\rho,ij}^\star \right)
    \end{bmatrix} = \vec{0}.
    \label{eq:acoustic-numerical-flux}
\end{equation}

To characterize the acoustic energy conservation of linearized numerical fluxes, we again use the Tadmor shuffle condition~\eqref{eq:tadmor-shuffle}. First, we define the augmented state $\hat{\vecfnc{U}}_\mathrm{ac} \defn \left[ \rho_0 \,\,\, \rho_1 \,\,\, \rho_0 v_1 \,\,\, p_1 \right]^\T$ at the continuous level and rewrite the linearized density-wave system~\eqref{eq:density-wave-linearized-laboratory} as
\[
\pder[\hat{\vecfnc{U}}_\mathrm{ac}]{t} + \pder[\hat{\vecfnc{F}}_\mathrm{ac}]{x} = \vec{0}, \qquad 
\hat{\vecfnc{F}}_\mathrm{ac}(\hat{\vecfnc{U}}_\mathrm{ac}) \defn \begin{bmatrix}
    \rho_0 v_0 \\
    v_0 \rho_1 + \rho_0 v_1 \\
    \rho_0 v_0 v_1 + p_1 \\
    v_0 p_1 + \gamma p_0 v_1 
\end{bmatrix} .
\]
Taking the pointwise acoustic energy~\eqref{eq:density-wave-acoustic-norm-conservation} as an entropy function, \ie $\fnc{S}_\mathrm{ac} \defn \rho_0 v_1^2 + p_1^2 / (\gamma p_0)$, we obtain the entropy variables and the entropy flux potential
\[
\vecfnc{W}_\mathrm{ac} \defn
    \left[ -v_1^2 \,\,\, 0 \,\,\, 2 v_1 \,\,\, 2 p_1 / (\gamma p_0) \right]^\T,
\qquad
\Psi_\mathrm{ac} \defn 2 v_1 p_1 + v_0 p_1^2 / (\gamma p_0).
\]
As with kinetic energy, this entropy is convex but not strictly convex, reflecting the fact that the entropy inequality only bounds the growth of the acoustic subsystem $\vec{q}_{\mathrm{ac}} = \left[ v_1 \,\,\, p_1 \right]^\T$. Plugging in $\vecfnc{W}_\mathrm{ac}$, $\Psi_\mathrm{ac}$, and the numerical flux $\hat{\vecfnc{F}}_{\mathrm{ac}}^{\raisebox{-0.5ex}{$\scriptstyle\star$}}$, formed by adjoining $\fnc{F}_\rho^\star$ to the first variations in~\eqref{eq:acoustic-numerical-flux}, into~\eqref{eq:tadmor-shuffle} yields
\begin{align}
    &\jump{v_1} \left( \delta \fnc{F}^\star_{\rho v} - v_0 \delta \fnc{F}^\star_{\rho} - \fnc{F}^\star_{\rho} \mean{v_1} \right)
+ \frac{\gamma-1}{\gamma p_0} \jump{p_1} \left( \delta \fnc{F}^\star_{e} - v_0 \delta \fnc{F}^\star_{\rho v} + \tfrac{1}{2} v_0^2 \delta \fnc{F}^\star_{\rho} \right)
    \notag \\
    &= \jump{v_1 p_1 + \frac{v_0}{2\gamma p_0} p_1^2}.
    \label{eq:aec-condition-1}
\end{align}
Although this fully characterizes acoustic-energy conservation, by using $\jump{a b} = \mean{a} \jump{b} + \mean{b} \jump{a}$ we can rewrite \eqref{eq:aec-condition-1} as simply $\jump{v_1}A=\jump{p_1}B$, where
\[
\begin{aligned}
A &\defn \delta\fnc F^\star_{\rho v}-v_0\delta\fnc F^\star_\rho
          -\fnc F^\star_\rho\mean{v_1}-\mean{p_1},\\
B &\defn \mean{v_1}+\frac{v_0}{\gamma p_0}\mean{p_1}
   -\frac{\gamma-1}{\gamma p_0}
   \left(\delta\fnc F_e^\star-v_0\delta\fnc F_{\rho v}^\star
          +\tfrac12v_0^2\delta\fnc F_\rho^\star\right).
\end{aligned}
\]
Setting $\jump{p_1} = 0$ or $\jump{v_1} = 0$ forces $A$ and $B$ to vanish, respectively. Linearity of $A$ and $B$ in the perturbation variables then implies that they are proportional to $\jump{p_1}$ and $\jump{v_1}$, respectively. From this we obtain 
\[
A_{ij} = \kappa_{ij} \jump{p_1}^{ij} \qquad \text{and} \qquad
B_{ij} = \kappa_{ij} \jump{v_1}^{ij}
\]
for some antisymmetric coefficient 
$\kappa_{ij} \defn \kappa(\rho_{0,i},\rho_{0,j},v_0,p_0)$ that is constant with respect to the perturbation variables. 
The antisymmetry $\kappa_{ij} = - \kappa_{ji}$ is a result of symmetry of $A_{ij}$ and $B_{ij}$ under the exchange of $i$ and $j$ and antisymmetry of $\jump{v_1}^{ij}$ and $\jump{p_1}^{ij}$.

We now formally define acoustic energy conservation. The subsequent theorem and proposition establish the property within a flux-differencing framework and characterize its relationship to PEP.

\begin{definition}[Acoustic energy conservation]
\label{defn:dw-acoustic-energy-conservation}
Fix $v_0\ne0$ and $p_0>0$, define the first variations $\delta \vecfnc{F}^\star$ as in \eqref{eq:dw-eq:pair_flux_first_variation}, and let $v_1$ and $p_1$ denote velocity and pressure perturbations. A symmetric, consistent, continuously differentiable two-point flux is \emph{acoustic-energy conserving} (AEC) for the Euler equations on $\mathcal M_{v_0,p_0}$ if 
\begingroup
\setlength{\abovedisplayskip}{\abovedisplayshortskip}
\begin{gather}
\label{eq:dw-eq:aec_definition1}
\delta \fnc{F}^\star_{\rho v} = v_0 \delta \fnc{F}^\star_{\rho} + \fnc{F}^\star_{\rho} \mean{v_1} + \mean{p_1} + \kappa \jump{p_1} , \\
(\gamma-1) \left( \delta \fnc{F}^\star_{e} - v_0 \delta \fnc{F}^\star_{\rho v} + \tfrac{1}{2} v_0^2 \delta \fnc{F}^\star_{\rho} \right) = \gamma p_0 \mean{v_1} + v_0 \mean{p_1} - \gamma p_0 \kappa \jump{v_1} ,
\label{eq:dw-eq:aec_definition2}
\end{gather}
\endgroup
for some antisymmetric function $\kappa(\rho_{0,i},\rho_{0,j},v_0,p_0) = - \kappa(\rho_{0,j},\rho_{0,i},v_0,p_0)$ of the baseflow state. 
\end{definition}

\begin{theorem}
\label{dw-prop:general_characterization}
Consider the non-dissipative flux-differencing scheme~\eqref{eq:flux-differencing-strong-form} for the periodic one-dimensional Euler equations~\eqref{eq:euler-state-flux}. If $\vecfnc{F}^\star$ is AEC in the sense of Definition~\ref{defn:dw-acoustic-energy-conservation}, then the linearization of~\eqref{eq:flux-differencing-strong-form} about $\mathcal M_{v_0,p_0}$ conserves the acoustic energy~\eqref{eq:acoustic_energy},
\ie $\mathrm{d}/\mathrm{d}t \norm{\vec{q}_1}_{\mathrm{ac},\Hnrm}^2=0$.
\end{theorem}

\begin{proof}
 Differentiating the acoustic energy~\eqref{eq:acoustic_energy} in time gives
\[
\frac12\der{t}\norm{\vec{q}_1}_{\mathrm{ac},\Hnrm}^2
=\sum_{i}\Hnrm_{ii}\left[v_{1,i}\der[(\rho_{0,i}v_{1,i})]{t}-\frac12v_{1,i}^2\der[\rho_{0,i}]{t}+\frac{p_{1,i}}{\gamma p_0}\der[p_{1,i}]{t}\right].
\]
Substituting~\eqref{eq:acoustic-numerical-flux}, the linearization of~\eqref{eq:flux-differencing-strong-form} about $\mathcal{M}_{v_0,p_0}$, along with the baseflow density evolution equation, then using skew-symmetry of $\mat Q$ and symmetry of the $(i,j)$-pair fluxes, yields
\begin{equation}
    \label{eq:dw-eq:acoustic_energy_pair_balance}
\frac12\der{t}\norm{\vec{q}_1}_{\mathrm{ac},\Hnrm}^2
=\sum_{i,j} \mat Q_{ij}\mathcal R_{\mathrm{ac},ij},
\end{equation}
where $R_{\mathrm{ac},ij}$ is defined to be the left-hand side of~\eqref{eq:aec-condition-1} for the $(i,j)$-pair fluxes.
Substituting the AEC conditions~\eqref{eq:dw-eq:aec_definition1}--\eqref{eq:dw-eq:aec_definition2}, the $\kappa_{ij}$ terms cancel, leaving
\[
\mathcal R_{\mathrm{ac},ij}
=\mean{p_1}^{ij}\jump{v_1}^{ij}+\mean{v_1}^{ij}\jump{p_1}^{ij}+\frac{v_0}{\gamma p_0}\mean{p_1}^{ij}\jump{p_1}^{ij}
=\jump{v_1p_1+\frac{v_0p_1^2}{2\gamma p_0}}^{ij}.
\]
Therefore, defining $\phi_i \defn v_{1,i} p_{1,i}+ v_{0} p_{1,i}^2 / (2\gamma p_{0})$, the double sum in~\eqref{eq:dw-eq:acoustic_energy_pair_balance} becomes
\[
\sum_{i,j} \mat Q_{ij} \mathcal R_{\mathrm{ac},ij} = \sum_{i,j} \mat Q_{ij} \phi_j - \sum_{i,j} \mat Q_{ij} \phi_i = \vec{1}^\T \mat{Q} \vec{\phi} - \vec{\phi}^\T \mat{Q} \vec{1} = 0.
\tag*{$\qed$}
\]
\end{proof}

\begin{proposition}
\label{dw-prop:pep_necessary}
All AEC fluxes satisfying Definition~\ref{defn:dw-acoustic-energy-conservation} are PEP in the sense of Definition~\ref{defn:pep}. 
\end{proposition}

\begin{proof}
Fix an arbitrary base pair $\vec u_{0,i}=\bU(\rho_{0,i})$ and $\vec u_{0,j}=\bU(\rho_{0,j})$ on the density-wave manifold~\eqref{eq:density-wave-manifold}. Consider now a small density change in the second state, \ie a perturbation with $\rho_{1,j} \neq 0$  and $\rho_{1,i}=v_{1,i}=v_{1,j}=p_{1,i}=p_{1,j}=0$. By Definition~\ref{defn:dw-acoustic-energy-conservation}, for this perturbation, the numerical flux satisfies
\begin{equation}
\delta\left(\fnc F_{\rho v}^\star-v_0\fnc F_\rho^\star\right)=0,
\qquad
\delta\left(\fnc F_e^\star-v_0\fnc F_{\rho v}^\star+\tfrac12v_0^2\fnc F_\rho^\star\right)=0.
\label{eq:pep-proof}
\end{equation}
Now hold the first state fixed and vary the second density continuously from $\rho_{0,j}$ to $\rho_{0,i}$ at fixed velocity and pressure. Since the path lies on the density-wave manifold, \eqref{eq:pep-proof} applies, so the derivatives of $\left(\fnc F_{\rho v}^\star-v_0\fnc F_\rho^\star\right)$ and $\left(\fnc F_e^\star-v_0\fnc F_{\rho v}^\star+\tfrac12v_0^2\fnc F_\rho^\star\right)$ with respect to the second density are zero everywhere along the path. Hence
$\fnc F_{\rho v}^\star-v_0\fnc F_\rho^\star = c_1$ and $\fnc F_e^\star-v_0\fnc F_{\rho v}^\star+\tfrac12v_0^2\fnc F_\rho^\star = c_2$ for some constants $c_1, c_2 \in \mathbb{R}$ along the path, including at the endpoints $\vecfnc F^\star(\vec u_{0,i},\vec u_{0,j})$ and $\vecfnc F^\star(\vec u_{0,i},\vec u_{0,i})$. Consistency of the numerical flux at $\vecfnc F^\star(\vec u_{0,i},\vec u_{0,i}) = \vecfnc F(\vec u_{0,i})$ gives $c_1 = p_0$ and $c_2 = p_0 v_0 / (\gamma-1)$. Combining the two expressions then yields the PEP definition~\eqref{eq:euler-pep-condition}. \qed
\end{proof}

The converse of Proposition~\ref{dw-prop:pep_necessary} is false. PEP fixes the flux to stay on the density-wave manifold in exact arithmetic, while AEC makes this restriction insensitive to perturbations. For example, the central flux is PEP, but
\[
\delta\fnc F_{\rho v}^\star-v_0\delta\fnc F_{\rho}^\star-\fnc F_{\rho}^\star\mean{v_1}-\mean{p_1}
=\frac{v_0}{4}\jump{\rho_0}\jump{v_1},
\]
which violates~\eqref{eq:dw-eq:aec_definition1} as $\jump{v_1}$ cannot be made to cancel $\jump{p_1}$ for arbitrary states.

\begin{remark}
\label{dw-rem:kep_rec_internal_energy_condition}
If $\vecfnc F^\star$ is a symmetric, consistent, continuously differentiable flux that satisfies the KEP condition~\eqref{eq:euler-kep-condition}, then differentiating~\eqref{eq:euler-kep-condition} and restricting to $\mathcal M_{v_0,p_0}$ gives
\[
\delta\fnc F_{\rho v}^\star
=v_0\delta\fnc F_{\rho}^\star+\fnc F_{\rho}^\star\mean{v_1}+\mean{p_1}.
\]
Thus the first AEC condition~\eqref{eq:dw-eq:aec_definition1} automatically holds with $\kappa_{ij}=0$, while the second AEC condition~\eqref{eq:dw-eq:aec_definition2} simplifies to
\begin{equation}
    \label{eq:dw-eq:aec_kep_definition}
\delta \fnc{F}_e^\star
=
\tfrac{1}{2}v_0^2 \delta \fnc{F}_\rho^\star
+ v_0 \fnc{F}_\rho^\star \mean{v_1}
+ \frac{\gamma}{\gamma-1}
\bigl(p_0\mean{v_1}+v_0\mean{p_1}\bigr).
\end{equation}
\end{remark}

\subsection{A revisited survey of two-point fluxes} \label{sec:twopoint-flux-survey}

We now analyze the AEC property of the fluxes introduced in \S\ref{sec:euler-two-point-fluxes}. From~\eqref{eq:dw-eq:aec_definition1} and~\eqref{eq:dw-eq:aec_definition2}, we define the acoustic energy defects
\begingroup
\setlength{\abovedisplayskip}{\abovedisplayshortskip}
\begin{align}
\Theta_{\mathrm{ac},v}
&\defn \delta\fnc{F}_{\rho v}^{\star}-v_0\delta\fnc{F}_{\rho}^{\star}
-\fnc{F}_{\rho}^{\star}\mean{v_1}-\mean{p_1}-\kappa\jump{p_1},
\label{eq:aec-velocity-defect}\\
\label{eq:aec-pressure-defect}
\Theta_{\mathrm{ac},p}
&\defn (\gamma-1)\left(\delta\fnc{F}_{e}^{\star}-v_0\delta\fnc{F}_{\rho v}^{\star}
+\tfrac12v_0^2\delta\fnc{F}_{\rho}^{\star}\right)
\\ &\quad-\gamma p_0\mean{v_1}-v_0\mean{p_1}+\gamma p_0\kappa\jump{v_1}, \notag
\end{align}
\endgroup
where every term is understood to be evaluated along the density-wave manifold with constant $v_0 \neq 0$ and $p_0 > 0$ after linearization.
Since $\kappa$ can be arbitrary, we adopt the convention of selecting $\kappa$ to cancel any coefficients of $\jump{p_1}$ in \eqref{eq:aec-velocity-defect}.
Note that the $\kappa$ terms cancel in the actual change in acoustic energy~\eqref{eq:dw-eq:acoustic_energy_pair_balance}. AEC follows if and only if both $\Theta_{\mathrm{ac},v}=0$ and $\Theta_{\mathrm{ac},p}=0$.

\paragraph{Pressure product-mean family \eqref{eq:euler-p-product-mean-family}:}
Since this flux is KEP, Remark~\ref{dw-rem:kep_rec_internal_energy_condition} dictates that the velocity defect~\eqref{eq:aec-velocity-defect} vanishes with \(\kappa=0\), while~\eqref{eq:aec-pressure-defect} simplifies to
\begin{equation}
    \label{eq:aec-pressure-defect-kep}
\Theta_{\mathrm{ac},p}^{\mathrm{KEP}} =
(\gamma-1)
\left( \delta\fnc{F}_{e}^{\star}
- \tfrac{1}{2}v_0^2 \delta \fnc{F}_\rho^\star
- v_0 \fnc{F}_\rho^\star \mean{v_1} \right)
- \gamma p_0\mean{v_1}
- \gamma v_0\mean{p_1} .
\end{equation}
Since the two base pressures and velocities coincide at $p_0$ and $v_0$, symmetry and consistency ensure that
\begin{gather*}
 \delta\!\mean{v} = \mean{v_1} , \qquad
 \delta\!\mean{p}_p=\mean{p_1}, \\ 
 \delta\!\mean{v^2}_\mathrm{prod} = 2 v_0 \mean{v_1} , \qquad 
\delta\!\mean{p \cdot v}_\mathrm{prod} = p_0 \mean{v_1} + v_0 \mean{p_1}.
\end{gather*}
Then for the pressure product-mean family,
$\delta\fnc{F}_{\rho}^{\star} = v_0 \delta\!\mean{\rho}_\rho + \mean{\rho}_\rho \mean{v_1}$ and 
\begin{align*}
\delta\fnc{F}_{e}^{\star} &= \tfrac{1}{\gamma-1} \left( v_0 \mean{p_1} + p_0 \mean{v_1} \right) + \tfrac{1}{2} \big( v_0^3 \delta\!\mean{\rho}_\rho + 3 v_0^2 \mean{\rho}_\rho \mean{v_1} \big) \\ &\quad + p_0 \mean{v_1} + v_0 \mean{p_1}.
\end{align*}
Plugging these into \eqref{eq:aec-pressure-defect-kep} gives
$\Theta_{\mathrm{ac},p}^{\mathrm{p-prodKEP}} = 0 $. Therefore, the entire pressure product-mean family \eqref{eq:euler-p-product-mean-family} is AEC, including the arithmetic-mean KEEP-PE flux of Shima~\etal

\paragraph{Separated product-mean family \eqref{eq:euler-dual-mean-family}:}
We proceed similarly to the pressure product-mean family. That is, $\Theta_{\mathrm{ac},v}^{\mathrm{s-prodKEP}} = 0 $, while $\Theta_{\mathrm{ac},p}^{\mathrm{s-prodKEP}}$ is given by~\eqref{eq:aec-pressure-defect-kep}. However, since $\mean{\varepsilon}_\varepsilon$ now implicitly contains $\rho$, it cannot be simplified as we did with $\mean{p}_p$. We are left with
\begin{equation}
\begin{aligned}
\Theta_{\mathrm{ac},p}^{\mathrm{s-prodKEP}}
&= \Big((\gamma-1) \mean{\rho}_{\rho}\mean{\varepsilon}_{\varepsilon}\big|_{\mathcal M_{v_0,p_0}}-p_0\Big)\mean{v_1}
\\ &\quad+ v_0\left((\gamma-1)\delta\bigl(\mean{\rho}_{\rho}\mean{\varepsilon}_{\varepsilon}\bigr)-\mean{p_1}\right).
\label{eq:aec-separated-defect}
\end{aligned}
\end{equation}
The first bracketed term vanishes when $\vecfnc{F}^\star$ is PEP. AEC then requires the first variation of \((\gamma-1)\mean{\rho}_{\rho}\mean{\varepsilon}_{\varepsilon}\) to equal \(\mean{p_1}\). This is satisfied by the geometric/geometric member as $(\gamma-1)\mean{\rho}_\mathrm{geom} \mean{\varepsilon}_\mathrm{geom} = (\gamma-1) \mean{\rho \varepsilon}_\mathrm{geom} = \mean{p}_\mathrm{geom}$. In general, however, this family is not AEC.
For Ranocha's EC, KEP, and PEP flux, for example, this product of means is instead \(\mean{\rho}_{\log}/\mean{\rho/p}_{\log}\). Taking its first variation then gives
\begin{equation}
\Theta_{\mathrm{ac},p}^{\mathrm{Ran}}
= -v_0 \zeta(\rho_0) \jump{p_1}, \qquad
\zeta(\rho)
\defn
\big(\mean{\rho}_{\log}-\mean{\rho}\big) / \jump{\rho}, \quad \rho_{i} \neq \rho_{j},
\label{eq:aec-ranocha-defect}
\end{equation}
where if $\rho_{i} = \rho_{j} = \rho$, we define $\zeta(\rho) = 0$ by continuous extension. Note that numerical implementations of the logarithmic mean already employ a series expansion near $\rho_{i} = \rho_{j}$~\cite{ranocha2018comparison,ismailRoe2009}.
Other notable members of this family include the arithmetic/harmonic and harmonic/arithmetic PEP fluxes with
\begin{equation}
\Theta_{\mathrm{ac},p}^{\mathrm{arith/harm}}
=-\Theta_{\mathrm{ac},p}^{\mathrm{harm/arith}}
= \tfrac{1}{4} v_0\jump{\rho_0}\jump{p_1} / \mean{\rho_0},
\label{eq:aec-harmonic-defects}
\end{equation}
and the Kuya~\etal\ KEEP flux with
\begin{equation}
\Theta_{\mathrm{ac},p}^{\mathrm{Kuya}}
=\frac{\jump{\rho_0}}{4}
\left(
\frac{p_0}{\rho_{0,i}\rho_{0,j}}\bigl(\jump{\rho_0}\mean{v_1}+v_0\jump{\rho_1}\bigr)
-v_0\jump{\frac{p_1}{\rho_0}-\frac{p_0\rho_1}{\rho_0^2}}
\right).
\label{eq:aec-kuya-defect}
\end{equation}

\paragraph{Pressure arithmetic-mean KEP family~\eqref{eq:euler-mkep-family}:}
Once again proceeding with $\Theta_{\mathrm{ac},v}^{p\mathrm{-arithKEP}} = 0 $ and $\Theta_{\mathrm{ac},p}^{p\mathrm{-arithKEP}}$ given by~\eqref{eq:aec-pressure-defect-kep}, we follow the same steps as for the pressure product-mean family to show that $\Theta_{\mathrm{ac},p}^{p\mathrm{-arithKEP}}=0$. Hence for any choice of $\mean{\rho}_\rho$, \eqref{eq:euler-mkep-family} is AEC, where we recall that $\mean{\rho}_\rho = \mean{\rho}$ recovers the modified KEP flux of Singh and Chandrashekar.

\paragraph{Central, Ducros~\eqref{eq:euler-ducros-flux} and Kennedy--Gruber~\eqref{eq:euler-kennedy-gruber-flux} fluxes:}
The central and Ducros fluxes give the same defects,
\begin{equation}
\Theta_{\mathrm{ac},v}^{\mathrm{D}}
=\Theta_{\mathrm{ac},v}^{\mathrm{central}}
=\frac{v_0}{4}\jump{\rho_0}\jump{v_1},
\qquad
\Theta_{\mathrm{ac},p}^{\mathrm{D}}=\Theta_{\mathrm{ac},p}^{\mathrm{central}}=0.
\label{eq:aec-ducros-defects}
\end{equation}
On the other hand, since the internal-energy term of the KEP Kennedy--Gruber flux is the same as Kuya~\etal's flux, we find that 
$\Theta_{\mathrm{ac},v}^{\mathrm{KG}}=0$ and
$\Theta_{\mathrm{ac},p}^{\mathrm{KG}}=\Theta_{\mathrm{ac},p}^{\mathrm{Kuya}}$.

\paragraph{Chandrashekar flux~\eqref{eq:euler-chandrashekar-flux}:}
For brevity, we do not include the full derivation here. The main result is
\begin{equation}
\Theta_{\mathrm{ac},v}^{\mathrm{Ch}}=0,\qquad
\Theta_{\mathrm{ac},p}^{\mathrm{Ch}}
=\Theta_{\mathrm{ac},p}^{\mathrm{Ran}}+ \tfrac{\gamma}{4} p_0 \jump{\rho_0} \jump{v_1} / \mean{\rho_0}.
\label{eq:aec-chandrashekar-defects}
\end{equation}

\subsection{Entropy-conservative AEC corrections}
\label{dw-sec:ec_kep_pep_rec}

Suppose we wish to correct the acoustic energy defects of the EC Ranocha and Chandrashekar fluxes as
\begin{equation} \label{eq:corrected-fluxes}
\begin{aligned}
\vecfnc{F}^\star_{\mathrm{Ran-AEC}}(\bu_i,\bu_j) &\defn \vecfnc{F}^\star_{\mathrm{Ran}}(\bu_i,\bu_j) + \vecfnc{C}_{\mathrm{Ran}}(\bu_i,\bu_j) , \\
\vecfnc{F}^\star_{\mathrm{Ch-AEC}}(\bu_i,\bu_j) &\defn \vecfnc{F}^\star_{\mathrm{Ch}}(\bu_i,\bu_j) + \vecfnc{C}_{\mathrm{Ch}}(\bu_i,\bu_j).
\end{aligned}
\end{equation}
To determine a general form of these corrections $\vecfnc{C}$, we impose that they (a) vanish under the Tadmor shuffle condition~\eqref{eq:tadmor-shuffle}, \ie $\jump{\bw}^\T \vecfnc{C} = 0$, to preserve the EC property, and (b) satisfy $\vecfnc{C}_{\rho v} = \mean{v} \vecfnc{C}_{\rho}$ to leave the pressure term in the momentum flux intact and retain KEP for the Ranocha flux. A general form that satisfies these properties is
\begin{equation}
\vecfnc C (\bu_i,\bu_j)
= \tilde{\fnc{C}}(\bu_i,\bu_j)
\begin{bmatrix}
\jump{w_3} \\
\mean{v} \jump{w_3} \\
-\jump{w_1} - \mean{v} \jump{w_2} 
\end{bmatrix}
\label{eq:aec-correction-direction}
\end{equation}
for some scalar antisymmetric two-point correction function $\tilde{\fnc{C}}$ that will be carefully selected to cancel the acoustic energy defects. Recall the entropy variables $\vec{w} \defn \vecfnc{W}(\bu)$ are given in~\eqref{eq:euler-mathematical-entropy}.
We can further restrict $\tilde{\fnc{C}}$ by enforcing PEP. Since both uncorrected fluxes are already PEP, condition~\eqref{eq:euler-pep-condition} becomes
\begin{align*}
0 = \fnc{C}_{e} \vert_{\fnc{M}_{v_0,p_0}} - \tfrac{1}{2} v_0^2 \fnc{C}_{\rho} \vert_{\fnc{M}_{v_0,p_0}}
 &= - \tilde{\fnc{C}} \left. \left( \jump{w_1} + v_0 \jump{w_2} + \tfrac{1}{2} v_0^2 \jump{w_3} \right) \right\vert_{\fnc{M}_{v_0,p_0}} \\
&= - \tilde{\fnc{C}}(\vecfnc{U}(\rho_i),\vecfnc{U}(\rho_j)) \frac{\gamma}{\gamma -1} \jump{\log \rho_0} .
\end{align*}
Therefore, PEP forces $\tilde{\fnc{C}}$ to vanish on the density-wave manifold. We now consider its linearizations.
Since $\vecfnc{C}$ leaves the momentum pressure term intact, by Remark~\ref{dw-rem:kep_rec_internal_energy_condition} it contributes nothing to $\Theta_{\mathrm{ac},v}$. 
Then, following~\eqref{eq:aec-pressure-defect-kep}, it contributes the following to $\Theta_{\mathrm{ac},p}$,
\[
(\gamma-1)
\big( \delta\fnc{C}_{e}
- \tfrac{1}{2}v_0^2 \delta \fnc{C}_\rho
- v_0 \fnc{C}_\rho \mean{v_1} \big)
= - \gamma \jump{\log \rho_0} \delta \tilde{\fnc{C}},
\]
where we used $\tilde{\fnc{C}}= 0$ on $\mathcal M_{v_0,p_0}$ to drop the $\fnc{C}_\rho$ term in brackets and terms containing perturbations in $\vec{w}$. Therefore, we must choose $\tilde{\fnc{C}}$ such that $\delta \tilde{\fnc{C}} = \Theta_{\mathrm{ac},p} / (\gamma \jump{\log \rho_0})$. We propose the following choices:
\begin{equation}
\label{eq:ranocha-correction}
\begin{aligned}
    \delta \tilde{\fnc{C}}_\mathrm{Ran} &= - \tfrac{1}{\gamma} v_0 \, \zeta(\rho_0)  \jump{p_1} / \jump{\log \rho_0} 
    \\ \implies \quad
    \tilde{\fnc{C}}_\mathrm{Ran} &\defn - \tfrac{1}{\gamma} \mean{v} \zeta(\rho) \jump{p} / \jump{\log \rho}
\end{aligned}
\end{equation}
and
\begin{equation}
\label{eq:chandrashekar-correction}
\begin{aligned}
    \delta \tilde{\fnc{C}}_\mathrm{Ch} &= \delta \tilde{\fnc{C}}_\mathrm{Ran} + \tfrac{1}{4} p_0 \mean{\rho_0}_{\log} \jump{v_1} / \mean{\rho_0}
    \\ \implies \quad
    \tilde{\fnc{C}}_\mathrm{Ch} &\defn \tilde{\fnc{C}}_\mathrm{Ran} + \tfrac{1}{4} \mean{\rho}_{\log} \jump{v} / \mean{\rho/p}
\end{aligned}
\end{equation}
where we used the pressure mean $\mean{\rho}/\mean{\rho/p}$ in $\tilde{\fnc{C}}_\mathrm{Ch}$ to match the Chandrashekar momentum flux and simplified with $\jump{\rho_0}/\jump{\log\rho_0}=\mean{\rho_0}_{\log}$. 
Due to the presence of $\jump{p}$ and $\jump{v}$, both corrections are symmetric and vanish on the density-wave manifold. 
Note that $\zeta(\rho) / \jump{\log \rho} = - \tfrac{1}{12}$ when $\rho_i = \rho_j$ by continuous extension.
We formalize the EC, KEP, PEP, and AEC properties of these corrected fluxes in the following theorem.

\begin{theorem} \label{thm:corrected-fluxes}
The corrected Ranocha and Chandrashekar fluxes defined in~\eqref{eq:corrected-fluxes} with~\eqref{eq:aec-correction-direction}, \eqref{eq:ranocha-correction}, and \eqref{eq:chandrashekar-correction} are EC, PEP, and AEC. The corrected Ranocha flux is furthermore KEP.
\end{theorem}
\begin{proof}
The corrected fluxes are EC because they satisfy the Tadmor shuffle condition~\eqref{eq:tadmor-shuffle},
\[
\jump{\bw}^\T \vecfnc{F}^\star_{\mathrm{Ran-AEC}} = 
\jump{\bw}^\T \vecfnc{F}^\star_{\mathrm{Ran}} + 
\jump{\bw}^\T \vecfnc{C}_{\mathrm{Ran}} =
\jump{\bw}^\T \vecfnc{F}^\star_{\mathrm{Ran}} = 
\jump{\psi} ,
\]
where the last equality is proven in~\cite[\S7.4]{ranochathesis}. An analogous result holds for $\vecfnc{F}^\star_{\mathrm{Ch-AEC}}$ following~\cite{chandrashekar2013}. KEP~\eqref{eq:euler-kep-condition} follows similarly from $\vecfnc{C}_{\rho v} = \mean{v} \vecfnc{C}_{\rho}$. Finally we consider AEC, from which PEP follows by Proposition~\ref{dw-prop:pep_necessary}. 
Since $\tilde{\fnc{C}}_\mathrm{Ran}$ and $\tilde{\fnc{C}}_\mathrm{Ch}$ are proportional to $\jump{p}$ and $\jump{v}$, they vanish on $\fnc{M}_{v_0,p_0}$. Therefore,
\[
\begin{aligned}
\delta \vecfnc C 
&= \delta \tilde{\fnc{C}} 
\begin{bmatrix}
\jump{w_3} \\
\mean{v} \jump{w_3} \\
-\jump{w_1} - \mean{v} \jump{w_2} 
\end{bmatrix}
_{\fnc{M}_{v_0,p_0}}
\hspace{-1em} + \underbrace{\tilde{\fnc{C}} \vert_{\fnc{M}_{v_0,p_0}}}_{=0} \delta \!\begin{bmatrix}
\jump{w_3} \\
\mean{v} \jump{w_3} \\
-\jump{w_1} - \mean{v} \jump{w_2} 
\end{bmatrix} \\ 
&= - \delta \tilde{\fnc{C}} \, \frac{\jump{\rho_0}}{p_0} \!
\begin{bmatrix}
1 \\
v_0  \\
\frac{\gamma}{\gamma-1} p_0 / \mean{\rho_0}_{\log} + \frac{1}{2} v_0^2 
\end{bmatrix} .
\end{aligned}
\]
Since $\delta\fnc{C}_{\rho v}=v_0\delta\fnc{C}_\rho$, the contribution to the velocity defect~\eqref{eq:aec-velocity-defect} is
\[
\underbrace{\delta\fnc{C}_{\rho v}-v_0\delta\fnc{C}_\rho}_{=0}-\underbrace{\left.\fnc{C}_\rho\right|_{\fnc{M}_{v_0,p_0}}}_{=0} \mean{v_1}=0 .
\]
As $\Theta_{\mathrm{ac},v}^{\mathrm{Ran}}=\Theta_{\mathrm{ac},v}^{\mathrm{Ch}}=0$, \eqref{eq:dw-eq:aec_definition1} is satisfied. For the pressure defect~\eqref{eq:aec-pressure-defect},
\[
\begin{aligned}
&(\gamma-1)\left(\delta\fnc{C}_e-v_0\delta\fnc{C}_{\rho v}+\tfrac12 v_0^2\delta\fnc{C}_\rho\right)
\\ &\qquad=-(\gamma-1)\delta\tilde{\fnc{C}} \, \frac{\jump{\rho_0}}{p_0}
\!\left(\frac{\gamma p_0}{(\gamma-1)\mean{\rho_0}_{\log}}+\tfrac12 v_0^2-v_0^2+\tfrac12 v_0^2\right)
\\ &\qquad=-\gamma\frac{\jump{\rho_0}}{\mean{\rho_0}_{\log}}\delta\tilde{\fnc{C}}.
\end{aligned}
\]
Furthermore,
\begin{align*}
\delta \tilde{\fnc{C}}_\mathrm{Ch} = &- \tfrac{1}{\gamma} \delta \big( \mean{v} \zeta(\rho) / \jump{\log \rho} \big) \underbrace{\jump{p}_{\fnc{M}_{v_0,p_0}}}_{=0}
- \tfrac{1}{\gamma} \big( v_0 \zeta(\rho_0) / \jump{\log \rho} \big) \jump{p_1} \\
&+ \tfrac{1}{4} \delta \!\left(\mean{\rho}_{\log} / \mean{\rho/p} \right) \underbrace{\jump{v}_{\fnc{M}_{v_0,p_0}}}_{=0}
+ \tfrac{1}{4} \left( p_0 \mean{\rho_0}_{\log} / \mean{\rho_0} \right) \jump{v_1} ,
\end{align*}
which verifies the linearizations in~\eqref{eq:ranocha-correction} and \eqref{eq:chandrashekar-correction}. 
Therefore, the contributions to the pressure defect are
\begin{gather*}
-\gamma\frac{\jump{\rho_0}}{\mean{\rho_0}_{\log}}\delta\tilde{\fnc{C}}_\mathrm{Ran}
= v_0 \frac{\jump{\rho_0}}{\mean{\rho_0}_{\log} \jump{ \log \rho_0}} \zeta(\rho_0)\jump{p_1}
=v_0\zeta(\rho_0)\jump{p_1}=-\Theta_{\mathrm{ac},p}^{\mathrm{Ran}},\\
-\gamma\frac{\jump{\rho_0}}{\mean{\rho_0}_{\log}}\delta\tilde{\fnc{C}}_\mathrm{Ch}
=-\Theta_{\mathrm{ac},p}^{\mathrm{Ran}}-\frac{\gamma p_0}{4\mean{\rho_0}}\jump{\rho_0}\jump{v_1}=-\Theta_{\mathrm{ac},p}^{\mathrm{Ch}},
\end{gather*}
where the last equalities follow from~\eqref{eq:aec-ranocha-defect} and \eqref{eq:aec-chandrashekar-defects}. The defects vanish, and~\eqref{eq:dw-eq:aec_definition2} is satisfied. \qed
\end{proof}

\subsection{Revisited numerical experiments away from vacuum} \label{sec:revisited-experiments}

\begin{figure}[tp]
    \centering
    \captionsetup[subfigure]{justification=centering,singlelinecheck=false}

    \begin{subfigure}[t]{0.29\linewidth}
        \includegraphics[width=\linewidth,trim={10 10 10 10},clip]{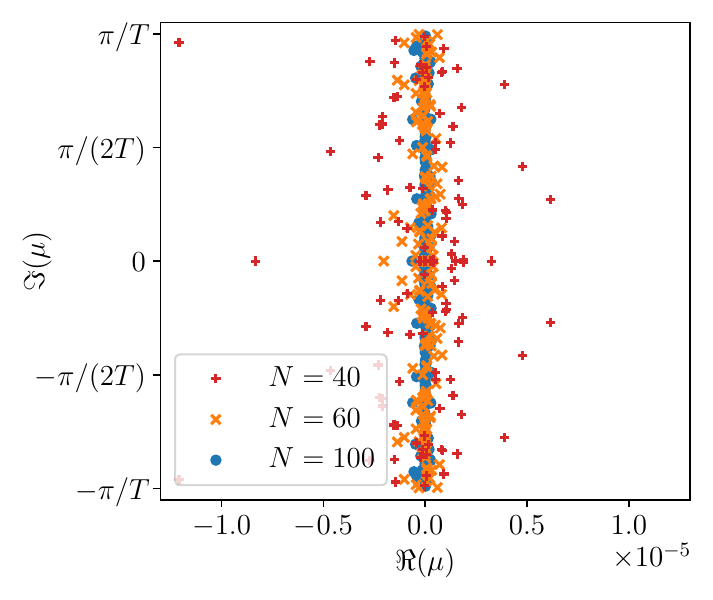}
    \end{subfigure}\hfill
    \begin{subfigure}[t]{0.233\linewidth}
        \includegraphics[width=\linewidth,trim={73 10 10 10},clip]{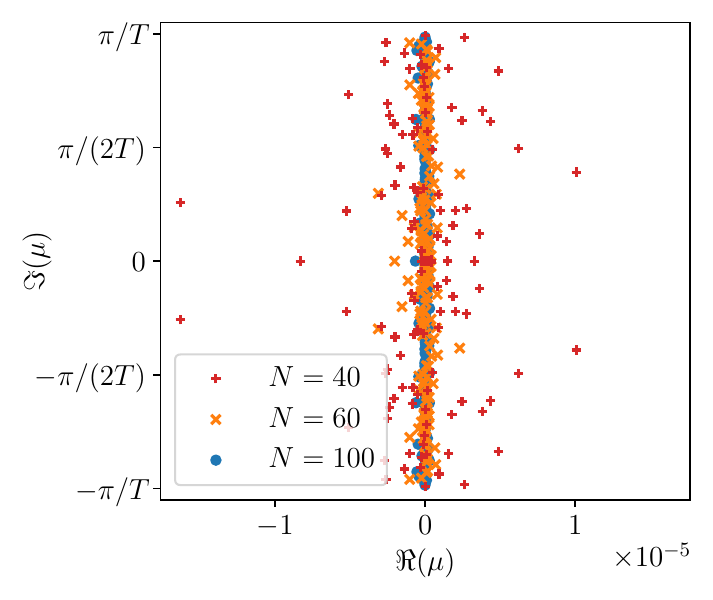}
    \end{subfigure}\hfill
    \begin{subfigure}[t]{0.233\linewidth}
        \includegraphics[width=\linewidth,trim={73 10 10 10},clip]{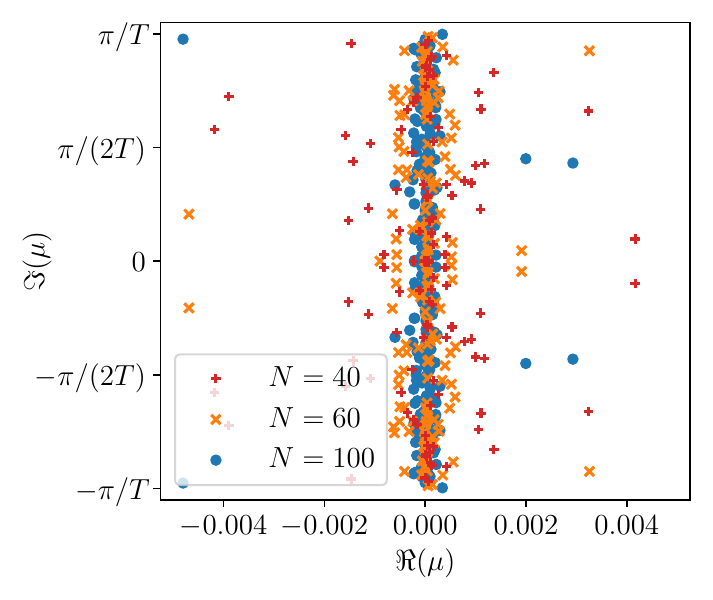}
    \end{subfigure}\hfill
    \begin{subfigure}[t]{0.233\linewidth}
        \includegraphics[width=\linewidth,trim={73 10 10 10},clip]{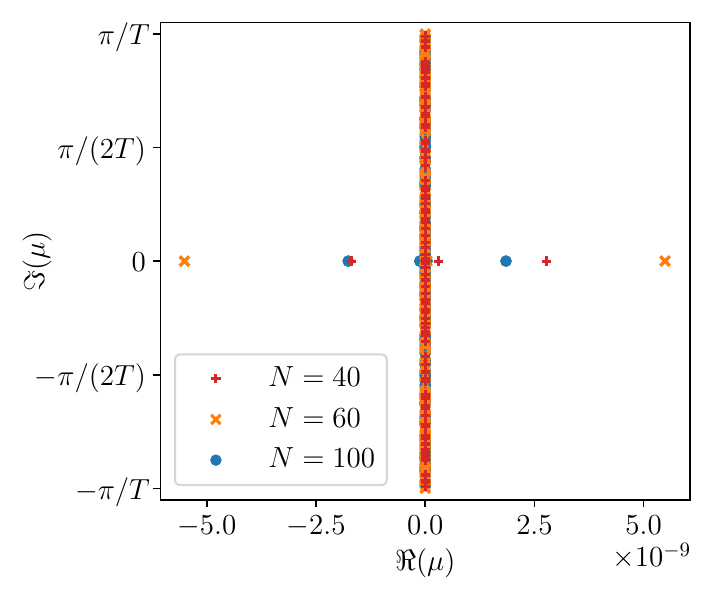}
    \end{subfigure}

    \vspace{0.5em}
    \begin{subfigure}[t]{0.29\linewidth}
        \includegraphics[width=\linewidth,trim={10 10 10 10},clip]{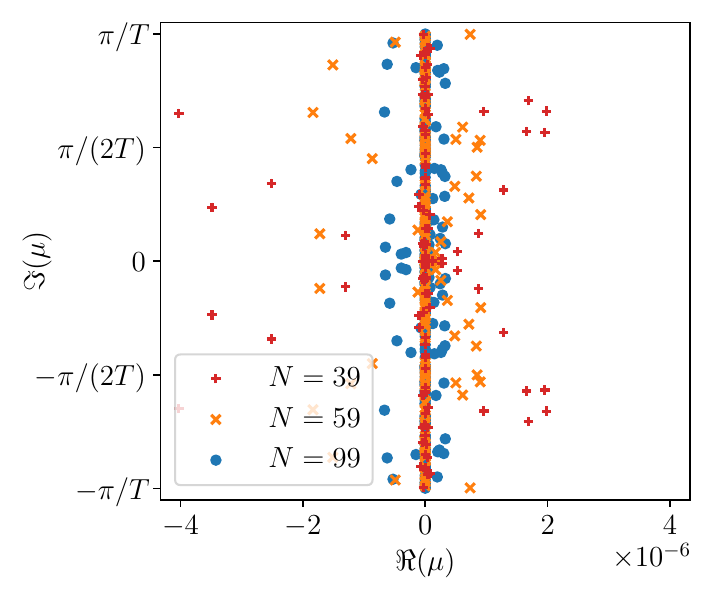}
        \caption{Corrected Ranocha}
        \label{fig:2floquet1}
    \end{subfigure}\hfill
    \begin{subfigure}[t]{0.233\linewidth}
        \includegraphics[width=\linewidth,trim={73 10 10 10},clip]{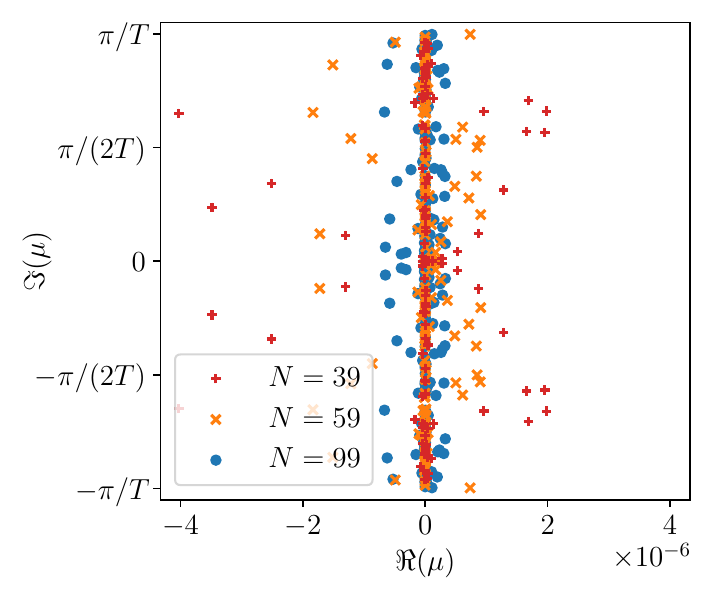}
        \caption{Corrected Chandrashekar}
        \label{fig:2floquet2}
    \end{subfigure}\hfill
    \begin{subfigure}[t]{0.233\linewidth}
        \includegraphics[width=\linewidth,trim={73 10 10 10},clip]{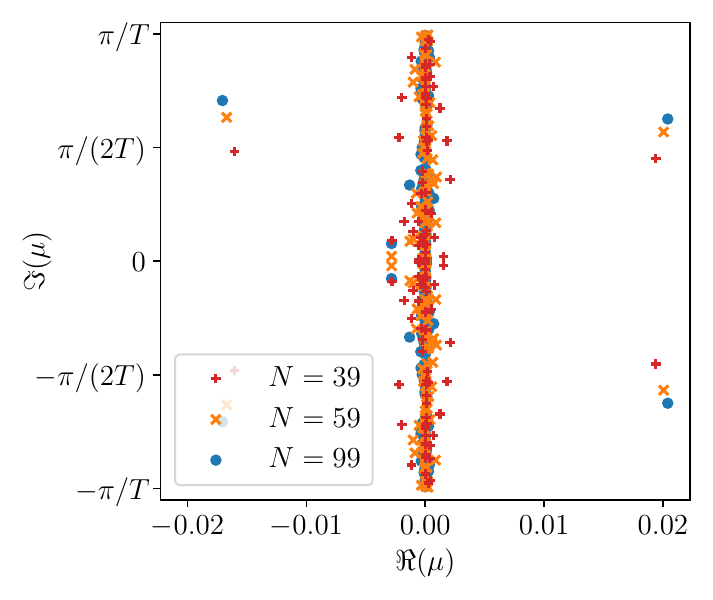}
        \caption{Kuya \etal or Kennedy--Gruber}
        \label{fig:2floquet3}
    \end{subfigure}\hfill
    \begin{subfigure}[t]{0.233\linewidth}
        \includegraphics[width=\linewidth,trim={73 10 10 10},clip]{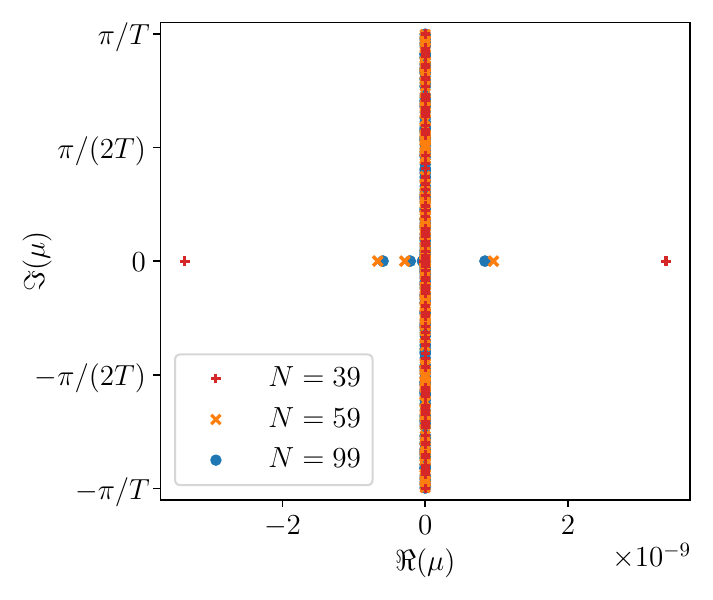}
        \caption{Central or Ducros}
        \label{fig:2floquet4}
    \end{subfigure}

    \caption{Floquet exponents for one period of the flux-differencing scheme~\eqref{eq:flux-differencing-strong-form} applied to the density-wave problem~\eqref{eq:density-wave-problem} using either a $p=4$ CSBP (top row) or 8\textsuperscript{th}-order circulant (bottom row) operator and various two-point fluxes. No interface or volume dissipation is used. Note the varying $x$-axes.}
    \label{fig:floquet_euler2}
\end{figure}

Equipped with this new perspective of the importance of conserving acoustic energy, we repeat the Floquet analysis of \S\ref{sec:floquet-euler_initial}. We use the same setup used for the uncorrected Ranocha and Chandrashekar EC fluxes, but in \figref{fig:floquet_euler2} now plot the Floquet exponents for the corrected Ranocha, corrected Chandrashekar, Kuya \etal, and central fluxes using degree $p=4$ CSBP and 8\textsuperscript{th}-order circulant operators. Similar results follow for LGL operators. With the acoustic energy correction, the EC fluxes now exhibit purely imaginary Floquet exponents indicating no unphysical sustained perturbation growth, up to negligible numerical errors that converge to zero with mesh refinement (see \cite[Appendix~E]{bercik_local_stability} for an explanation of these errors). By contrast, fluxes that do not conserve the acoustic energy, such as the Kuya~\etal flux, exhibit Floquet exponents with positive real parts and hence sustained perturbation growth. Since the Kennedy--Gruber flux has the same linearization as the Kuya~\etal flux, the same conclusions apply. The central and Ducros fluxes also exhibit purely imaginary Floquet exponents up to machine precision despite not being AEC, demonstrating that exact conservation of acoustic energy is a sufficient but not necessary condition to prevent sustained exponential perturbation growth in the density-wave problem. Explicit simulations of perturbation growth as in \S\ref{sec:floquet-euler_initial} confirm these conclusions, though we omit them here for brevity.

From these results we draw several important conclusions. First, as in~\cite{bercik_local_stability}, Floquet exponents are demonstrated to be an appropriate time-dependent diagnostic in place of the misleading frozen-time eigenvalues. Through both theoretical analysis and numerical experiments, we found that the Euler density-wave problem contains a mechanism for sustained unphysical perturbation growth that was not accounted for in the linear advection experiments of~\cite{bercik_local_stability}. In particular, if the linearized flux fails to conserve acoustic energy, perturbation amplification can persist over successive periods. Once this mechanism is corrected, we observe the same results as in~\cite{bercik_local_stability}. Entropy-conservative and other conservative split-form semidiscretizations are locally linearly stable for the Euler density-wave problem if they conserve the linearized acoustic energy. This emphasizes that unphysical perturbation growth is neither a consequence of using logarithmic means nor a non-central two-point flux. On the contrary, many two-point fluxes that employ only arithmetic means, such as the Kuya \etal and Kennedy--Gruber fluxes, exhibit unphysical perturbation growth. The next section, however, will explore the tradeoff that comes with these acoustic energy corrections for EC fluxes: a pressure-dependent mass flux.

\subsection{Pressure independence of the mass flux}
\label{dw-sec:relaxed_kep_tradeoff}

Careful examination of the AEC corrections~\eqref{eq:aec-correction-direction} will reveal that they introduce pressure dependence in the mass flux $\fnc{F}_\rho^\star$ both through $\jump{w_3} = - \jump{\rho/p}$ as well as $\tilde{\fnc{C}}$, which contains a term proportional to $\jump{p}$. The lack of a pressure-independent mass flux (PIMF) can make positivity of density more difficult to guarantee~\cite{ranocha2018comparison}, while pressure shocks can also lead to highly inaccurate density updates~\cite{derigs2017averaging}. These AEC corrections therefore come with a tradeoff that must be carefully assessed.
One may hope to retain both AEC and a PIMF by relaxing other constraints such as KEP, but the following proposition, related to Remark~4 of~\cite{ranocha2022preventing} showing that the Ranocha flux is the unique EC, KEP, and PEP flux with a PIMF, shows that this is not possible.

\begin{proposition}
\label{dw-prop:no_pressure_independent_relaxed_kep}
Let \(\vecfnc{F}^\star\) be a continuously differentiable EC two-point flux for the Euler equations. If its mass flux \(\fnc{F}_\rho^\star\) is independent of pressure, then it cannot be AEC in the sense of Definition~\ref{defn:dw-acoustic-energy-conservation}.
\end{proposition}

\begin{proof}
Fix \(v_i=v_j=v_0\) and positive densities \(\rho_i \neq \rho_j\). Explicitly, the Tadmor shuffle condition~\eqref{eq:tadmor-shuffle} is
\[
\left(\jump{\log\rho}+\frac{\jump{\log(\rho/p)}}{\gamma-1}\right)\fnc{F}_\rho^\star
-\jump{\rho/p}\left(\fnc{F}_e^\star-v_0\fnc{F}_{\rho v}^\star+\tfrac12v_0^2\fnc{F}_\rho^\star\right) = v_0\jump{\rho}.
\]
If the pressures are such that \(\jump{\rho/p}=0\), then \(\jump{\log(\rho/p)}=0\) as well, which fixes
\(\fnc{F}_\rho^\star=v_0\mean{\rho}_{\log}\). 
Furthermore, since the mass flux is independent of pressure, this must hold for all pressures at the fixed
densities $\rho_i, \rho_j$ and velocity $v_0$. 
Substituting this back into the shuffle condition and using $\mean{\rho}_{\log} \jump{\log \rho} = \jump{\rho}$
gives, whenever \(\jump{\rho/p}\ne0\),
\[
(\gamma-1)\left(\fnc{F}_e^\star-v_0\fnc{F}_{\rho v}^\star+\tfrac12v_0^2\fnc{F}_\rho^\star\right)
=v_0\mean{\rho}_{\log}\frac{\jump{\log(\rho/p)}}{\jump{\rho/p}}.
\]

Now consider a pure pressure perturbation on $\fnc{M}_{v_0,p_0}$, letting \(\rho_1=v_1=0\) at both nodes. Since $\rho_i \neq \rho_j$ but $p_i = p_j = p_0$, \(\jump{\rho/p}\ne0\).
Then using
\(\delta\jump{\log(\rho/p)}=-\jump{p_1}/p_0\) and
\(\delta\jump{\rho/p}=-\jump{\rho_0p_1}/p_0^2\) yields
\[
\begin{aligned}
(\gamma-1)\left(\delta\fnc{F}_e^\star-v_0\delta\fnc{F}_{\rho v}^\star+\tfrac12v_0^2\delta\fnc{F}_\rho^\star\right)
&=v_0\left(\jump{\rho_0p_1}-\mean{\rho_0}_{\log}\jump{p_1}\right)/\jump{\rho_0}\\
&=v_0\mean{p_1}-v_0\zeta(\rho_0)\jump{p_1},
\end{aligned}
\]
where \(\zeta\) is defined in \eqref{eq:aec-ranocha-defect}. The second
AEC condition~\eqref{eq:dw-eq:aec_definition2} requires this first variation
to equal \(v_0\mean{p_1}\). The remaining term is the Ranocha pressure defect \eqref{eq:aec-ranocha-defect}, which is nonzero for \(\jump{p_1}\ne0\) by the mean inequality $\mean{\rho_0}_\mathrm{log} < \mean{\rho_0}$. \qed
\end{proof}

The above proof also reveals the following important property of the Ranocha flux, which explains some of the observed differences between the Ranocha and Chandrashekar fluxes in the earlier numerical results.

\begin{corollary}
\label{cor:pressure-only-aec-defect}
Consider the total acoustic energy defect in~\eqref{eq:aec-condition-1}, which we define as
\begin{equation}
\Theta_{\mathrm{ac}}
\defn \jump{v_1}\Theta_{\mathrm{ac},v}
+ \frac{\jump{p_1}}{\gamma p_0}\Theta_{\mathrm{ac},p}.
\label{eq:aec-pair-defect}
\end{equation}
Among continuously differentiable EC two-point fluxes with a PIMF, on \(\fnc{M}_{v_0,p_0}\) the Ranocha flux possesses the smallest worst-case acoustic energy defect $\abs{\Theta_{\mathrm{ac}}}$ over all possible velocity and pressure perturbations of unit acoustic energy, \ie 
\[
\norm{\vec q_1}_{\mathrm{ac},ij}^2 \defn \rho_{0,i}v_{1,i}^2+\rho_{0,j}v_{1,j}^2+\frac{p_{1,i}^2+p_{1,j}^2}{\gamma p_0} = 1 .
\]
\end{corollary}

\begin{proof}
For pure pressure perturbations ($v_1=0$), Proposition~\ref{dw-prop:no_pressure_independent_relaxed_kep} showed that every EC flux with a PIMF has the same defect,
\[
\Theta_{\mathrm{ac}} = \frac{\jump{p_1}}{\gamma p_0}\Theta_{\mathrm{ac},p}^\mathrm{Ran} = -\frac{v_0}{\gamma p_0}\zeta(\rho_0)\jump{p_1}^2.
\]
By continuity, this also holds for $\rho_i = \rho_j$. Consider the perturbation $p_{1,i} = -p_{1,j} = \sqrt{\gamma p_0/2}$. Then $\norm{\vec q_1}_{\mathrm{ac},ij}^2 = 2 \big(\sqrt{\gamma p_0/2}\big)^2 / (\gamma p_0) = 1$, and
\[
\abs{\Theta_{\mathrm{ac}}} = \frac{1}{\gamma p_0} \abs{v_0 \zeta(\rho_0)} \left(2\sqrt{\gamma p_0/2}\right)^2  = 2 \abs{v_0 \zeta(\rho_0)} .
\]
For any EC flux with a PIMF, the worst-case acoustic defect must therefore be at least this large. For the Ranocha flux, this is also an upper bound. Since $\Theta_{\mathrm{ac},v}^\mathrm{Ran} = 0$, for a general perturbation of unit acoustic energy,
\begin{align*}
\abs{\Theta_{\mathrm{ac}}^\mathrm{Ran}} 
= \frac{\abs{\jump{p_1}}}{\gamma p_0} \abs{\Theta_{\mathrm{ac},p}^\mathrm{Ran}} 
&= \frac{1}{\gamma p_0} \abs{v_0 \zeta(\rho_0)} \jump{p_1}^2 \\ 
&\leq \frac{2}{\gamma p_0} \abs{v_0 \zeta(\rho_0)} (p_{1,i}^2 + p_{1,j}^2) 
\leq 2 \abs{v_0 \zeta(\rho_0)},
\end{align*}
where the final inequality follows from $ \frac{p_{1,i}^2+p_{1,j}^2}{\gamma p_0} \leq \norm{\vec q_1}_{\mathrm{ac},ij}^2 = 1$. \qed
\end{proof}

Corollary~\ref{cor:pressure-only-aec-defect} has immediate consequences for the unphysical growth of acoustic energy. Seen through~\eqref{eq:dw-eq:acoustic_energy_pair_balance}, a larger acoustic energy defect can drive faster instantaneous acoustic energy growth. Consider for example the Chandrashekar defect~\eqref{eq:aec-chandrashekar-defects}, which, compared to the Ranocha defect~\eqref{eq:aec-ranocha-defect}, contains an extra term  sensitive to velocity perturbations. This allows larger instantaneous changes in acoustic energy and is consistent with the larger Floquet growth rates of the Chandrashekar flux in \figref{fig:floquet_euler}. In comparison, while the Ranocha flux also does not conserve acoustic energy, Corollary~\ref{cor:pressure-only-aec-defect} shows that it minimizes the worst-case perturbation growth among all possible EC fluxes with a PIMF.  
This further explains why in Table~\ref{tab:floquet_comparison}, interface dissipation sufficed to suppress the perturbation growth in all Ranocha flux semidiscretizations, while some of the
Chandrashekar semidiscretizations additionally required volume dissipation.

The practical importance of this tradeoff between AEC and a PIMF remains to be assessed for problems beyond the simple density wave. One could argue that the unphysical perturbation growth rate of the Ranocha flux is numerically observed to be small,
and further that Corollary~\ref{cor:pressure-only-aec-defect} implies that its worst-case acoustic energy defect is $\order{}$ under mesh refinement, since $\zeta(\rho_0)$ in~\eqref{eq:aec-ranocha-defect} is $\order{}$ for any Lipschitz-continuous baseflow density $\rho_0$ bounded away from vacuum.
In this case, the small amount of interface and volume dissipation employed in a practical simulation should suffice in suppressing unphysical perturbation growth. On the other hand, long-time simulations that intentionally employ minimal numerical dissipation and have a solution with no pressure discontinuities may instead benefit from employing an AEC-corrected EC flux to guarantee
no unphysical perturbation growth. Future work should explore alternative strategies to reconcile these two properties, such as through entropy-stable flux-differencing discretizations that instead of using EC fluxes, adaptively switch between fluxes employing simpler non-logarithmic means~\cite{demichele2026adaptive}.

We conclude by summarizing in Table~\ref{tab:flux-properties} the properties of the many popular two-point Euler fluxes introduced in \S\ref{sec:euler-two-point-fluxes} and considered thus far.

\begin{table}[t]
\centering
\caption{Properties of popular two-point Euler fluxes introduced in \S\ref{sec:euler-two-point-fluxes}.}
\label{tab:flux-properties}
\small
\begin{tabular}{lccccc}
\toprule
Two-point flux & EC & KEP & PEP & AEC & PIMF\\
\midrule
Central & $\times$ & $\times$ & $\checkmark$ & $\times$ & $\checkmark$\\
Ducros & $\times$ & $\times$ & $\checkmark$ & $\times$ & $\checkmark$\\
Kennedy--Gruber & $\times$ & $\checkmark$ & $\times$ & $\times$ & $\checkmark$\\
Kuya \etal\ (KEEP) & $\times$ & $\checkmark$ & $\times$ & $\times$ & $\checkmark$\\
Shima \etal\ (KEEP-PE) & $\times$ & $\checkmark$ & $\checkmark$ & $\checkmark$ & $\checkmark$\\
Arithmetic/harmonic & $\times$ & $\checkmark$ & $\checkmark$ & $\times$ & $\checkmark$\\
Geometric/geometric & $\times$ & $\checkmark$ & $\checkmark$ & $\checkmark$ & $\checkmark$\\
Singh--Chandrashekar (mKEP) & $\times$ & $\checkmark$ & $\checkmark$ & $\checkmark$ & $\checkmark$\\
Ranocha & $\checkmark$ & $\checkmark$ & $\checkmark$ & $\times$ & $\checkmark$\\
Corrected Ranocha & $\checkmark$ & $\checkmark$ & $\checkmark$ & $\checkmark$ & $\times$\\
Chandrashekar & $\checkmark$ & $\times$ & $\checkmark$ & $\times$ & $\checkmark$\\
Corrected Chandrashekar & $\checkmark$ & $\times$ & $\checkmark$ & $\checkmark$ & $\times$\\
Ismail--Roe & $\checkmark$ & $\times$ & $\checkmark$ & $\times$ & $\times$\\
\bottomrule
\end{tabular}
\end{table}

\section{Perturbation growth near vacuum}
\label{sec:vacuum-euler}

Finally, here we address the problematic near-vacuum regime identified in~\cite{bercik_local_stability}. When the density is allowed to approach zero, the logarithmic mean used in EC fluxes can become highly inaccurate, leading to a poorly conditioned and highly nonnormal semidiscretization Jacobian. This triggers catastrophic perturbation growth that crashes the simulation due to positivity failures. This mechanism is independent of the acoustic-energy defect driven growth of \S\ref{sec:away-from-vacuum}, and can be mitigated by employing some form of positivity preservation to keep the solution bounded away from vacuum~\cite{bercik_local_stability}.

We extend the numerical experiments of \cite[\S 4.2]{bercik_local_stability}, which tested only the Ranocha EC flux, to include the Chandrashekar flux and its AEC-corrected variant. Just as in \S\ref{sec:floquet-euler_initial}, we run two separate simulations to track the perturbation density norm and acoustic energy growth. We also measure the baseflow error, the maximum unstable instantaneous eigenvalues $\lambda(\mat{J}(t))$, and the worst-case instantaneous growth rate of the perturbation norm, given by the largest eigenvalue of the symmetric part of the Jacobian $\tfrac12(\mat{J}+\mat{J}^\T)$, where $\mat{J}(\bu_0(t))$ is the linearized operator acting on $\bu_1$ in \eqref{eq:linearization-flux-differencing}.
We use the same density-wave problem~\eqref{eq:density-wave-problem} with initial conditions as proposed in~\cite{gassner_stability_2022},
\begin{equation} \label{eq:density-wave-profile}
    \rho(x,0) = 1 + 0.98 \sin{\left( 2 \pi x \right)} , \qquad
    v_0 = 0.1, \qquad
    p_0 = 20 ,
\end{equation}
with $\gamma = 1.4$ and $x \in [-1,1]$.
Due to the lack of reliable Floquet modes in the near-vacuum regime where Floquet analysis is inaccurate (see \cite[Appendix~E]{bercik_local_stability}), unlike in \S\ref{sec:floquet-euler_initial}, here we simply add a perturbation of random noise normalized to a maximum amplitude of $10^{-10}$. 
We employ 8\textsuperscript{th}-order centred circulant operators with $N_\mathrm{n}=39$ nodes, and optionally include matrix volume dissipation applied to either the conservative or entropy variables according to \cite{bercik_dissipation}, noting that the latter choice naturally assists in positivity preservation. We also optionally include the following crude positivity filter from~\cite{bercik_local_stability},
\begin{equation} \label{eq:eq_positivity_filter}
\phi_i \rightarrow \phi_i + \varepsilon_\mathrm{f} \log\!\left(1+e^{(\phi_{\mathrm{floor}}-\phi_i)/\varepsilon_\mathrm{f}} \right), \quad \varepsilon_\mathrm{f} = \tfrac{1}{12} \left( \phi_\mathrm{cut} - \phi_\mathrm{floor} \right) ,
\end{equation}
where we set $\phi_{\mathrm{floor}}=5\times10^{-4}$ and
$\phi_{\mathrm{cut}}=5\times10^{-2}$. We apply the filter to both the density and pressure variables, \ie $\phi_i = \rho_i$ and $\phi_i = p_i$, and apply it once per timestep after the final fourth-order Runge--Kutta update. It is
neither conservative, entropy-dissipative, nor design-order accurate.

\begin{figure}[tp]
    \centering
    \captionsetup[subfigure]{justification=centering,singlelinecheck=false,skip=2pt}

    \newcommand{\nearvacuumpanel}[3]{%
        \includegraphics[width=\linewidth,viewport={#2 #3 414 282},clip]{1dEuler_densitywave_near0_circulant_n39_#1.pdf}\par
    }
    \newcommand{\nearvacuumcolumn}[3]{%
        \begin{subfigure}[t]{\dimexpr\linewidth*\numexpr414-#2\relax/1088\relax}
            \offinterlineskip
            \nearvacuumpanel{#1_erhoH_perturbed}{#2}{51.5}
            \nearvacuumpanel{#1_vrhoH}{#2}{51.5}
            \nearvacuumpanel{#1_acousticH}{#2}{51.5}
            \nearvacuumpanel{#1_minu_perturbed}{#2}{51.5}
            \nearvacuumpanel{#1_lambdaJ_perturbed}{#2}{51.5}
            \nearvacuumpanel{#1_lambdaJsym_perturbed}{#2}{28}
            \caption{#3}
        \end{subfigure}%
    }

    \includegraphics[width=0.82\linewidth,
        trim={4bp 10bp 4bp 10bp},clip]{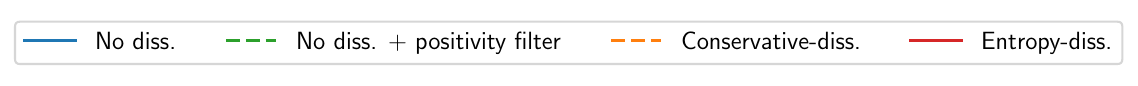}

    \nearvacuumcolumn{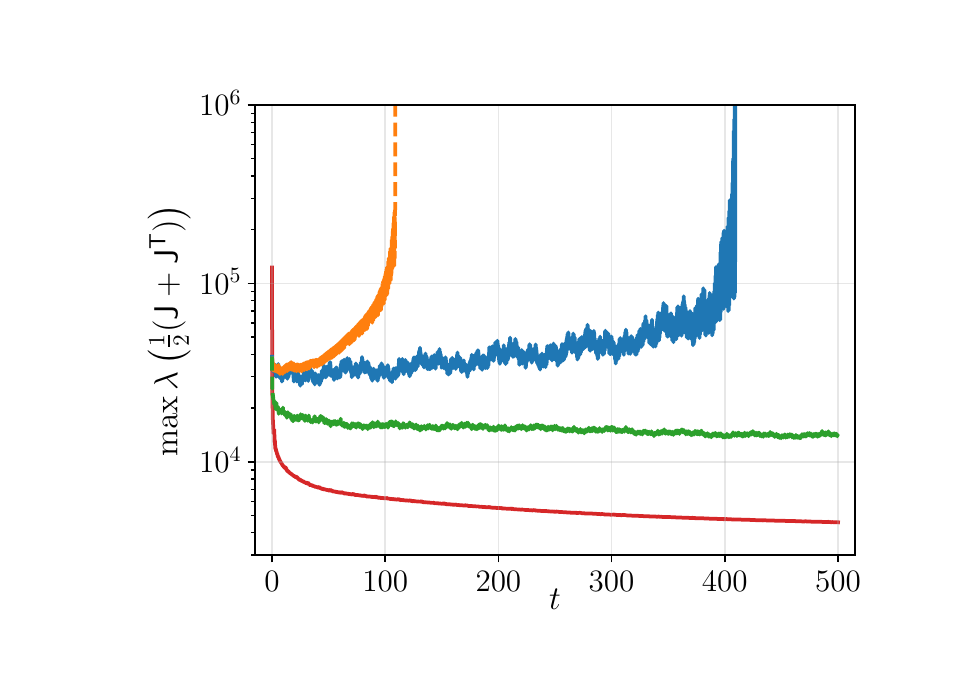}{66}{Ranocha}\hspace{0.01\linewidth}
    \nearvacuumcolumn{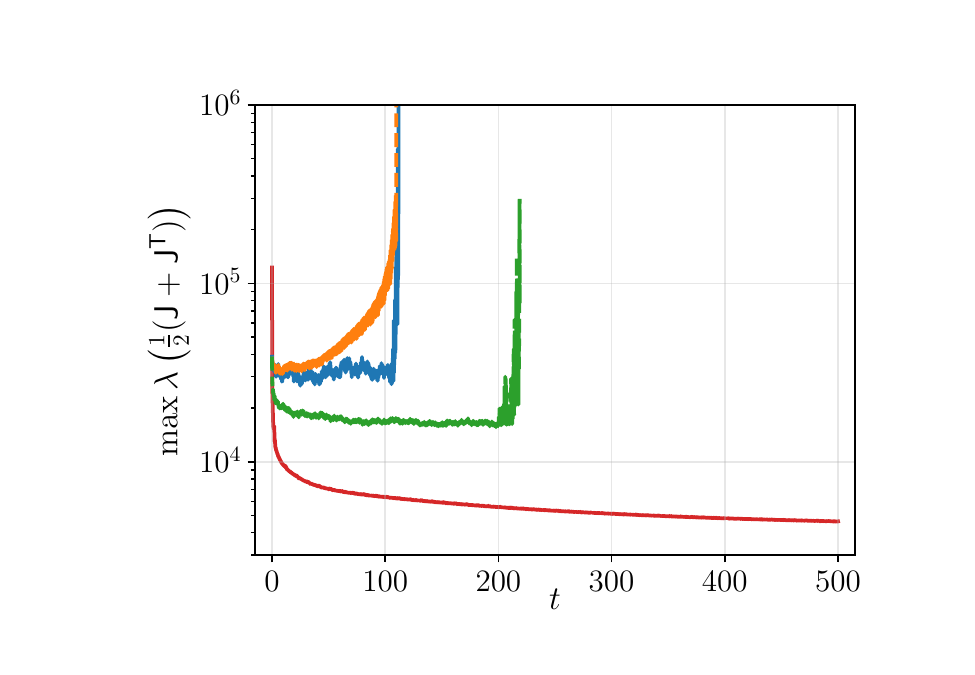}{117}{Chandrashekar}\hspace{0.01\linewidth}
    \nearvacuumcolumn{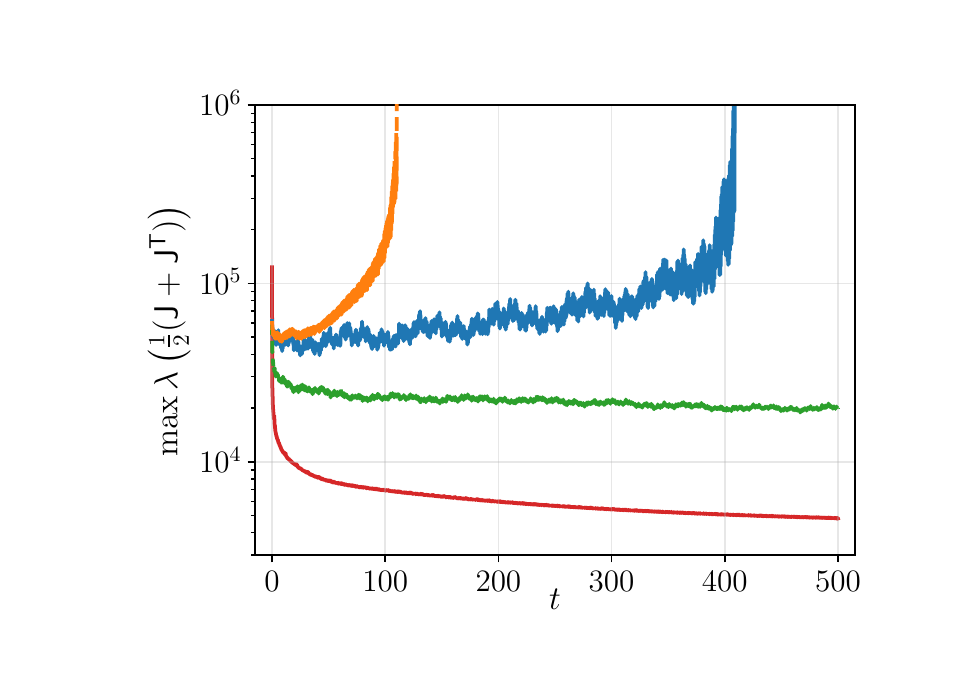}{117}{Corrected Chandrashekar}

    \caption{%
        (From top to bottom) Baseflow density error $\norm{\vecfnc{E}_\rho}_\Hnrm$,
        perturbation density norm $\norm{\vec{\rho}_1}_\Hnrm$, the square root of perturbation acoustic energy $\norm{\vec{q}_1}_{\mathrm{ac},\Hnrm}$, minimum baseflow density $\min \vecfnc{\rho}_0$, maximum instantaneous unstable eigenvalues $\max \Re(\lambda(\mat{J}))$, and maximum instantaneous perturbation growth $\max \lambda(\tfrac12(\mat{J}+\mat{J}^\T))$ for the near-vacuum problem~\eqref{eq:density-wave-profile} with an 8\textsuperscript{th}-order circulant operator, $N_\mathrm{n}=39$ nodes, and optional volume dissipation or positivity filtering.}
    \label{fig:dw-near-vacuum}
\end{figure}

Figure \ref{fig:dw-near-vacuum} shows the numerical error introduced in the baseflow convection of the entropy-conservative schemes to be significant, particularly in comparison to the error away from vacuum in \figref{fig:euler_perturbation_growth}.
Because the entropy variables become cusp-like at near-vacuum states~\cite{chanEtAl2022entropyProjection, bercik_dissipation}, the entropy-based dissipation also becomes excessively dissipative for this problem, introducing further numerical error. Consistent with \cite{bercik_local_stability}, despite compromising discrete conservation and design-order, the crude positivity-preserving filter reduces the overall numerical error by preventing the solution from approaching vacuum where the logarithmic means are inaccurate. 
For the entropy-stable schemes with the Ranocha flux and without positivity-preserving mechanisms, the same catastrophic errors observed in \cite{bercik_local_stability} appear as the solution approaches the near-vacuum regime: 
The numerical baseflow error grows rapidly, and both the eigenvalues of the linearized Jacobian and the worst-case instantaneous perturbation growth blow up. The latter, driven by nonnormality of the linearized operator, leads to significant transient growth that also causes the perturbations to blow up. On the contrary, when the solution is prevented from entering the near-vacuum regime, no significant perturbation growth is observed, despite the presence of eigenvalues with large positive real parts in the linearized operator. This behaviour is more consistent with the away-from-vacuum results of \S\ref{sec:away-from-vacuum}, where the Ranocha flux exhibited either negligible or very slow spurious perturbation growth.
For the non-dissipative case here, some slow perturbation growth is observed before the catastrophic failure occurs, with the growth rate increasing as the solution approaches vacuum. This is consistent with the acoustic energy defect \eqref{eq:aec-ranocha-defect} becoming larger near vacuum as $\mean{\rho_0}_{\log} - \mean{\rho_0}$ grows with the inaccuracy of the logarithmic mean.

We see a different mode of failure, however, for the Chandrashekar flux. In this case, significant perturbation growth is observed well before the baseflow density approaches vacuum. This perturbation growth is therefore not driven by ill-conditioning of the linearized operator, but instead by the large acoustic energy defect of the Chandrashekar flux identified in \S\ref{sec:twopoint-flux-survey}. While the highly dissipative entropy-variable volume dissipation therefore suppresses this growth, neither the weaker conservative-variable dissipation nor the crude positivity-preserving filter are sufficient. By contrast, the AEC-corrected Chandrashekar flux exhibits no acoustic energy growth and no significant perturbation growth before the catastrophic near-vacuum failure. When the baseflow solution is allowed to approach vacuum, we observe a nearly identical failure mode to the Ranocha flux.
This reinforces the discussion following Corollary~\ref{cor:pressure-only-aec-defect}, which conjectured that since the Ranocha flux has the smallest acoustic energy defect among all EC fluxes with a PIMF, the unphysical perturbation growth it exhibits is already small enough to not pose a significant concern in most practical simulations.
Even without the AEC correction, the Ranocha flux is able to robustly run this problem as long as the solution is kept sufficiently away from vacuum. Furthermore, since the results in Table~\ref{tab:floquet_comparison} further demonstrated that additional interface dissipation is sufficient to remove all measurable unphysical growth altogether, it is reasonable to expect negligible perturbation growth in most practical simulations employing the Ranocha flux, some small amount of numerical dissipation, and a positivity-preserving mechanism.

\section{Conclusions}
\label{sec:conclusions}

We have studied the unphysical growth of perturbations in flux-differencing discretizations of the density-wave problem for the Euler equations. We showed that the conservation of linearized acoustic energy is sufficient to rule out sustained unphysical growth, and we derived conditions on two-point fluxes to guarantee this property. Acoustic energy conservation was proved to be a stronger condition than pressure equilibrium preservation.

Using the discrete Floquet analysis introduced in~\cite{bercik_local_stability}, we showed that if the linearizations of the nonlinear two-point fluxes fail to conserve acoustic energy, perturbations can experience sustained growth over successive periods. We characterized these acoustic energy defects for various popular two-point fluxes for the Euler equations, and found that the Ranocha flux minimizes this defect among all entropy-conservative fluxes with a pressure-independent mass flux. We also proposed explicit corrections for the Ranocha and Chandrashekar entropy-conservative fluxes that restore acoustic energy conservation, and numerically verified that the corrected discretizations exhibit no unphysical perturbation growth.
However, these corrections necessarily introduce pressure dependence in the mass flux, which can be problematic in certain flow regimes. 

The problematic near-vacuum density-wave experiments of~\cite{gassner_stability_2022} were also revisited. Unlike the conclusions of~\cite{bercik_local_stability} which considered only the Ranocha flux, in the absence of numerical dissipation, the Chandrashekar entropy-conservative flux exhibited significant perturbation growth due to local linear instability, eventually triggering positivity failures. 
With the acoustic-energy correction, however, the spurious modal perturbation growth was suppressed, and the failure mode reverted to the mechanism identified in~\cite{bercik_local_stability}: the inaccuracy of the logarithmic mean in the near-vacuum regime introduces large numerical errors and induces highly nonnormal semidiscrete Jacobians. This leads to catastrophic short-time perturbation growth, but primarily through transient amplification rather than sustained modal growth.

Extending this analysis to more general flows requires advances in the understanding of their continuous perturbation dynamics. 
The time-periodic sound waves of Temple and Young~\cite{temple_young_sound} and the compressible Couette flows studied in \cite{antonelli_dolce_marcati_couette,nonisentropic_couette} provide possible
test problems.
The role of physical viscosity in the Navier--Stokes equations in damping perturbation growth, however, also remains unclear.
The incompatibility identified in this work between acoustic-energy conservation, entropy conservation, and pressure independence of the mass flux demands further investigation.
The use of asymptotically entropy-conservative fluxes~\cite{deMichele2023asymptotically} or adaptive flux-differencing discretizations that switch between different two-point fluxes~\cite{demichele2026adaptive} may provide a path forward.
Otherwise, the tradeoff between acoustic energy conservation and a pressure-independent mass flux for practical problems should be assessed.

\begin{acknowledgements}
    Generative AI (ChatGPT Codex) was used to assist in the algebra for linearizing the various two-point fluxes, as well as in the verification of proofs. 
\end{acknowledgements}

\section*{Statements and declarations}

\subsection*{Funding}
This research was supported by the University of Toronto.

\subsection*{Data Availability}
The scripts to reproduce all of the numerical results are accessible via the open-source repository \url{https://github.com/alexbercik/ESSBP/tree/main/Paper-DensityWave}.

\appendix
\section{Global periodic SBP assembly}
\label{app:periodic-sbp-assembly}

Consider a typical non-dissipative flux-differencing SBP-SAT semidiscretization with $N_{\mathrm e}$ elements or blocks (\eg see \cite{crean2018entropy}) and periodic boundary conditions. In element $\kappa$, let $\Hnrm_\kappa$ be the positive diagonal quadrature matrix, $\mat D_\kappa=\Hnrm_\kappa^{-1}\mat Q_\kappa$ the SBP derivative matrix, and $\vec t_{\mathrm L,\kappa}$ and $\vec t_{\mathrm R,\kappa}$ the left and right boundary interpolation vectors.
The local SBP identities are
\[
    \mat Q_\kappa\vec 1=\vec 0,\qquad
    \mat Q_\kappa+\mat Q_\kappa^\T=\mat E_\kappa,\qquad
    \mat E_\kappa\defn\vec t_{\mathrm R,\kappa}\vec t_{\mathrm R,\kappa}^\T
    -\vec t_{\mathrm L,\kappa}\vec t_{\mathrm L,\kappa}^\T .
\]
Let $N_\kappa$ denote the number of nodes in element $\kappa$ and take element
indices periodically. The one-dimensional form of the non-dissipative
flux-differencing scheme of~\cite[Eqs.~(6)--(7)]{crean2018entropy} is
\begin{equation}
    \label{eq:element-flux-differencing-sat-local}
    \begin{aligned}
    \Hnrm_{\kappa,ii} \der[\bu_{\kappa,i}]{t}
    +\sum_{j=1}^{N_\kappa}(2\mat Q_\kappa-\mat E_\kappa)_{ij}
        \vecfnc F^\star(\bu_{\kappa,i},\bu_{\kappa,j})
    &= t_{\mathrm L,\kappa,i}\sum_{j=1}^{N_{\kappa-1}}
        t_{\mathrm R,\kappa-1,j}\vecfnc F^\star(\bu_{\kappa,i},\bu_{\kappa-1,j}) \\
    &-t_{\mathrm R,\kappa,i}\sum_{j=1}^{N_{\kappa+1}}
        t_{\mathrm L,\kappa+1,j}\vecfnc F^\star(\bu_{\kappa,i},\bu_{\kappa+1,j}) .
    \end{aligned}
\end{equation}
This can be converted to the SAT-free form~\eqref{eq:flux-differencing-strong-form} by stacking the element-local solutions $\bu_\kappa$ into a global vector $\bu$. 
We similarly form the global diagonal matrix $\Hnrm=\operatorname{blkdiag}(\Hnrm_1,\ldots,\Hnrm_{N_{\mathrm e}})$ and 
\begingroup
\setlength{\arraycolsep}{8pt}
\renewcommand{\arraystretch}{1.5}
\[
    \mat Q=\left[
    \begin{array}{c|c|c|c|c}
        \ddots & \ddots & \ddots & \mat 0 & \\
        \hline
        \mat 0 & -\tfrac12\vec t_{\mathrm L,\kappa}\vec t_{\mathrm R,\kappa-1}^\T
        & \mat Q_\kappa-\tfrac12\mat E_\kappa
        & \tfrac12\vec t_{\mathrm R,\kappa}\vec t_{\mathrm L,\kappa+1}^\T & \mat 0 \\
        \hline
        & \mat 0 & \ddots & \ddots & \ddots
    \end{array}\right] ,
\]
\endgroup
where the corner blocks corresponding to periodic boundaries are wrapped as in a circulant operator. It is straightforward to verify that $\mat Q^\T + \mat Q = \vec{0}$, and since $\mat E_\kappa\vec 1=\vec t_{\mathrm R,\kappa}-\vec t_{\mathrm L,\kappa}$, 
\[
    (\mat Q\vec 1)_\kappa
    =\mat Q_\kappa\vec 1-\tfrac12\mat E_\kappa\vec 1
    +\tfrac12(\vec t_{\mathrm R,\kappa}-\vec t_{\mathrm L,\kappa})
    =\vec 0 .
\]
Consequently, the global operator $\mat D = \Hnrm^{-1}\mat Q$ is a periodic SBP operator satisfying $\mat D\vec 1=\vec 0$. If the blocks contain endpoint nodes, the global operator retains two distinct degrees of freedom at each interface and periodic boundary. Interface and volume dissipation can be added separately.

\bibliographystyle{spmpsci-citeorder}
\bibliography{references}
\end{document}